\documentclass[11pt,reqno,letterpaper]{amsart}
\usepackage[T1]{fontenc}
\usepackage{lmodern,microtype,amssymb,mathtools}
\usepackage[letterpaper,textwidth=6.03in,textheight=8.82in,centering,headheight=14pt,headsep=19pt,footskip=28pt]{geometry}
\usepackage{xcolor,tikz}
\usetikzlibrary{arrows.meta,calc,positioning}
\definecolor{navy}{HTML}{1F4259}
\definecolor{sea}{HTML}{006967}
\definecolor{clay}{HTML}{984424}
\definecolor{slate}{HTML}{485766}
\usepackage[colorlinks=true,linkcolor=navy,citecolor=sea,urlcolor=sea,
 bookmarksnumbered=true,pdftitle={Absolutely exotic fillings of 3-manifolds}]{hyperref}
\newtheorem{theorem}{Theorem}[section]
\newtheorem{proposition}[theorem]{Proposition}
\newtheorem{lemma}[theorem]{Lemma}
\newtheorem{corollary}[theorem]{Corollary}
\theoremstyle{definition}

\newtheorem{definition}[theorem]{Definition}
\newtheorem{remark}[theorem]{Remark}
\numberwithin{equation}{section}
\newcommand{\Z}{\mathbb Z}
\newcommand{\R}{\mathbb R}

\newcommand{\wt}{\widetilde}
\newcommand{\bd}{\partial}
\newcommand{\nat}{\mathbin{\natural}}

\DeclareMathOperator{\Int}{int}

\DeclareMathOperator{\sd}{sd}
\DeclareMathOperator{\im}{im}
\newcommand{\abs}[1]{\lvert #1\rvert}
\newcommand{\pair}[2]{\langle #1,#2\rangle}

\title[Absolutely exotic fillings of 3-manifolds]{\large Absolutely exotic fillings of $3$-manifolds}
\date{}
\author{Rustam Sadykov}
\begin{document}
\begin{abstract}
We show that every nonempty closed orientable $3$-manifold $Y$ bounds infinitely
many compact connected orientable smooth $4$-manifolds which are
homeomorphic relative to $Y$ and pairwise nondiffeomorphic. For nonorientable $Y$ and every
positive integer $n$ we obtain $n+1$ pairwise nondiffeomorphic
fillings homeomorphic relative to $Y$.
\end{abstract}
\maketitle

\section{Introduction}\label{sec:intro}

A \emph{filling} of a closed $3$-manifold $Y$ is a compact connected
smooth $4$-manifold $W$ together with an identification $\bd W=Y$.
A homeomorphism of two fillings is \emph{relative to $Y$} if it is the
identity on $Y$ under the given identifications. The fillings form an
\emph{absolutely exotic pair} if they are homeomorphic and there is no
diffeomorphism between them, even if we allow an arbitrary restriction
to the boundary and a reversal of orientation.

Let $P_0$ and $P_1$ be compact simply connected oriented smooth $4$-manifolds with
the same connected boundary $Z$. Suppose that $P_0$ and $P_1$ are
homeomorphic relative to $Z$. Suppose also that $P_0$ contains a
smoothly embedded sphere of self-intersection $-1$ and that $P_1$ contains no smoothly embedded sphere of self-intersection $1$ or $-1$.
Lemma~\ref{lem:caps} gives such caps; there $P_1$ is Stein.
Thus $Z$ bounds two compact connected $4$-manifolds which are
homeomorphic relative to $Z$ and not diffeomorphic.
We will use $P_i$ to construct similar fillings for every given smooth closed
orientable $3$-manifold $Y$.

\begin{figure}[htb]
\centering
\begin{tikzpicture}[scale=.97,every node/.style={font=\small}]
\foreach \x/\j in {0/0,7/1}{
\begin{scope}[xshift=\x cm]
\fill[navy!6] (0,0) rectangle (2.95,1.56);
\fill[sea!10] (2.95,0)--(4.17,0) arc (-90:90:.78)--(2.95,1.56)--cycle;
\draw[navy,thick] (0,0)--(4.17,0) arc (-90:90:.78)--(0,1.56)--cycle;
\draw[sea,densely dashed,thick] (2.95,0)--(2.95,1.56);
\node[left] at (0,.78) {$Y$};
\node[above,sea] at (2.95,1.56) {$Z$};
\node at (1.03,.78) {$N$};
\node at (4.01,1.27) {$P_{\j}$};
\node[below] at (2.3,-.05) {$W_{\j}$};
\end{scope}}
\draw[clay,very thick] (3.96,.62) ellipse (.52 and .32);
\draw[clay,very thick] (10.10,.62) ellipse (1.07 and .36);
\end{tikzpicture}
\caption{The sphere on the left lies in $P_0$. The image of this sphere
under a hypothetical diffeomorphism might cross $Z$ as on the right.}
\label{fig:seam}
\end{figure}
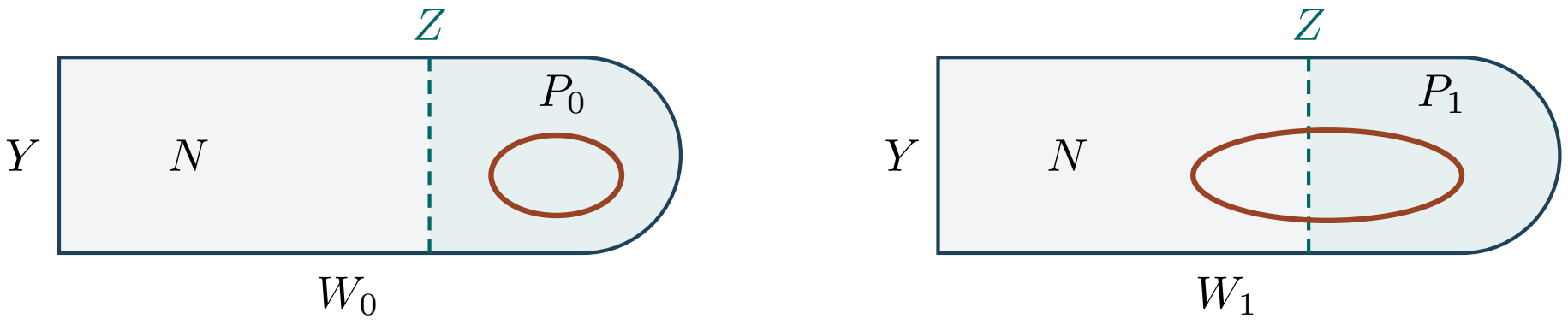

For this purpose, given $Y$, take an orientable cobordism $N$ between $Z$ and
$Y$ and put
\[
                     W_i=N\cup_Z P_i,\qquad i=0,1.
\]
Clearly, the two manifolds $W_i$ are homeomorphic relative to $Y$.
The sphere of self-intersection $-1$ in $P_0$ is still a sphere
in $W_0$.
We will construct a cobordism $N$ for which $W_1$ contains no smoothly
embedded sphere of self-intersection $1$ or $-1$ (Figure~\ref{fig:seam}).

\cite[Problem~4.6]{K3} in the list of Baykur, Kirby and Ruberman
 asks whether each closed orientable $3$-manifold
bounds an absolutely exotic pair of orientable $4$-manifolds.
We prove a somewhat stronger statement.

\begin{theorem}\label{thm:orient}
Every nonempty closed orientable $3$-manifold $Y$ admits infinitely many
orientable fillings which are homeomorphic relative to $Y$ and pairwise
absolutely exotic.
\end{theorem}

We distinguish these fillings by a diffeomorphism invariant of the
universal cover (\S\ref{sec:infinite}), which does not depend on the
boundary identification or on the orientation. Hence any two of the fillings form an
absolutely exotic pair.

Remark~(2) following \cite[Problem~4.6]{K3}
raises the same question for nonorientable $3$-manifolds. Here we prove the following.

\begin{theorem}\label{thm:non}
Given a nonempty closed nonorientable $3$-manifold $Y$ and a positive integer
$n$, there are $n+1$ fillings of $Y$ which are homeomorphic relative
to $Y$ and pairwise absolutely exotic.
\end{theorem}

 In Theorem~\ref{thm:non} the
homeomorphism type of the filling may depend on $n$.
In both theorems the fillings $W$ can be chosen so that for each
component $Y_j$ of $Y$ the inclusion induces a monomorphism
$\pi_1(Y_j)\to\pi_1(W)$.

\subsection{Earlier results}
Several classes of $3$-manifolds were known to bound infinitely many
exotic $4$-manifolds. For example, Yasui
\cite[Theorem~9.2(1)]{Yas} proved this for connected weakly
symplectically fillable $3$-manifolds.
Here $Y$ is the oriented boundary of a compact symplectic
$4$-manifold $(W,\omega)$ and carries a positive contact structure
$\xi$ with $\omega|_\xi>0$.

Etnyre, Min and Mukherjee obtained, under additional hypotheses,
simply connected fillings. See \cite[Theorems~1.1, 1.2 and Remarks~1.4--1.5]{EMM}
for the distinction between arbitrary diffeomorphisms and those fixed
on the boundary. They also treated rational homology $3$-spheres
which separate a closed definite $4$-manifold
\cite[Theorem~1.6]{EMM}.
For another construction of exotic pairs when the weak filling has
vanishing third Betti number see Iida, Mukherjee and Taniguchi
\cite[Theorem~1.17]{IMT}. For nonorientable fillings of an orientable
$Y$, arguments similar to those of Kreck
\cite{Kre} produce an exotic pair for every closed orientable
$3$-manifold \cite[Problem~4.6, Remark~(2)]{K3}.
Kasprowski, Orson, Powell and Ray proved that such fillings can be
chosen homeomorphic relative to $Y$ and not even stably diffeomorphic
relative to $Y$ \cite[\href{https://arxiv.org/pdf/2608.23523\#page=1}{Theorem~1.1(i)}]{KOPR}.

Akbulut and Ruberman constructed absolutely exotic compact contractible
$4$-manifolds \cite[\href{https://arxiv.org/pdf/1410.1461\#page=2}{Theorem~B}]{AR}. Yasui showed that every closed connected oriented $3$-manifold is homology
cobordant to one which bounds infinitely many compact simply connected
pairwise absolutely exotic $4$-manifolds
\cite[\href{https://arxiv.org/pdf/2501.18584\#page=3}{Corollary~1.4(3)}]{Yas2}.

\subsection{Organization of the paper}
In \S\ref{sec:idea} we define the $P$-embedding property and state
Proposition~\ref{prop:main}: for a suitable cobordism $N$ between $Z$
and $Y$, every manifold $W(P)$ obtained by gluing a simply connected
cap $P$ to $N$ along $Z$ has the $P$-embedding property, or its
unoriented version when $Y$ is nonorientable. With $P=B^4$
we obtain a filling of $Y$ with the $B^4$-embedding property
(Corollary~\ref{cor:empty}). With two caps of Akbulut and Yasui we
obtain an absolutely exotic pair of fillings
(Corollary~\ref{cor:pair}). In
\S\ref{sec:infinite} we apply Proposition~\ref{prop:main} to infinitely many
caps $X_p$ of Akbulut and Yasui and prove
Theorem~\ref{thm:orient}. We prove Proposition~\ref{prop:main} in
\S\S\ref{sec:cover}--\ref{sec:embed}. In \S\ref{sec:cover} we
construct $N$ by relative hyperbolization, together with a covering
space $V\to N$. In \S\ref{sec:blocks} we cut $V$ into balls and
products, and in \S\ref{sec:embed} we embed neighborhoods of compact
subsets of $\wt W(P)$. We prove Theorem~\ref{thm:non}
in \S\ref{sec:non}.

Throughout the paper $I=[0,1]$, $B^k$ denotes the standard closed
$k$-ball and $S^{k-1}=\bd B^k$. We write $\wt X$ for the universal
cover of a connected space $X$ and $\Int X$ for the interior of a
manifold $X$. We write $A\nat A'$ for the boundary connected sum
of two $4$-manifolds. Homology and cohomology have integral coefficients
unless otherwise specified.

\section{The idea of the proof}\label{sec:idea}

\begin{definition}\label{def:emb}
Let $P$ be a compact oriented smooth $4$-manifold with boundary. We
say that a connected smooth $4$-manifold $X$ has the \emph{$P$-embedding property}
if every compact subset of $\Int\wt X$ has an open neighborhood which
embeds smoothly in the interior of a finite oriented boundary connected
sum of copies of $P$ and $B^4$.
If copies of $P$ with the opposite orientation are also allowed, we
speak of the \emph{unoriented} $P$-embedding property.
\end{definition}

For example, $T^2\times B^2$ has the
$B^4$-embedding property. Indeed, its universal cover is
$\R^2\times B^2\subset\R^4$.
Consequently, every simply connected manifold which embeds smoothly
in the interior of $T^2\times B^2$ embeds
smoothly in $\R^4$.
In particular every smoothly embedded $2$-sphere in the interior of $T^2\times B^2$ has self-intersection zero, since its lift has the same
normal bundle and represents zero in $H_2(\R^4)$.

\begin{proposition}\label{prop:main}
Let $Y$ be a
closed $3$-manifold and $Z$ a closed connected orientable $3$-manifold.
Let $Y_1,\ldots,Y_r$ be the connected components of $Y$.
There is a compact connected smooth cobordism $N$ between $Z$
and $Y$, orientable if $Y$ is orientable, with the following property. Let $P$ be any compact simply
connected oriented smooth $4$-manifold with boundary identified with
$Z$, and put $W(P)=N\cup_Z P$.

If $Y$ is orientable, then
$W(P)$ has the $P$-embedding property. In general, $W(P)$ has
the unoriented $P$-embedding property. Moreover, each inclusion $Y_j\to W(P)$
induces a monomorphism on fundamental groups.
\end{proposition}

We call $P$ a \emph{cap} for the boundary component $Z$ of $N$.

We construct $N$ as a PL manifold and then smooth it
(\S\ref{subsec:PL}). The cap is glued by a diffeomorphism.

 Taking the cap to be a ball in
Proposition~\ref{prop:main}, we obtain the following corollary.

\begin{corollary}\label{cor:empty}
Every closed $3$-manifold $Y$ bounds a compact connected smooth
$4$-manifold $W$ that has the $B^4$-embedding
property. We may take
$W$ orientable when $Y$ is orientable. In particular, every compact
simply connected smooth manifold which embeds smoothly in $\Int W$
embeds smoothly in $S^4$.
\end{corollary}
\begin{proof}
Apply Proposition~\ref{prop:main} with $Z=S^3$ and $P=B^4$, and
let $N$ be the resulting cobordism. Put
$W=W(B^4)=N\cup_{S^3}B^4$. Then $\bd W=Y$, and $W$ is orientable
when $Y$ is. Since $B^4$ has an orientation reversing
diffeomorphism, the unoriented $B^4$-embedding property is the same as
the $B^4$-embedding property. A finite boundary
connected sum of copies of $B^4$ is diffeomorphic to $B^4$. Its
interior is diffeomorphic to $\R^4$.
For the last assertion lift the given embedding to the universal
cover of $W$. The lift is an embedding with compact image. Composing
with the neighborhood embedding and with $\R^4\subset S^4$ completes the proof.
\end{proof}

\subsection{Homotopy ball caps}\label{subsec:homotopy}
Suppose $\Sigma$ is a smooth homotopy
$4$-sphere, i.e., a closed smooth manifold homotopy equivalent to
$S^4$, and suppose that the homotopy $4$-ball $P=\Sigma\setminus\Int B^4$ admits no smooth embedding into $S^4$, where $B^4\subset\Sigma$ is a smoothly embedded ball.
The existence of such a sphere is asserted in \cite[Theorem~1.1(3)]{X}.
For a related argument with a globally embeddable cover of a closed
manifold see \cite[Corollary~20]{Ver}.

For the filling $W$ of Corollary~\ref{cor:empty} the manifolds
$W$ and $W\#\Sigma$ then form an absolutely exotic pair. Indeed, the connected sum
replaces the cap $B^4$ of $W=N\cup_{S^3}B^4$ by the cap $P$, a topological ball. Thus the
fillings are homeomorphic relative to $Y$. A diffeomorphism back to
$W$ would restrict to a smooth embedding of $P$ in $\Int W$. Since $P$ is
contractible, Corollary~\ref{cor:empty} would embed it smoothly in
$S^4$, a contradiction. The same argument shows that $W\#\Sigma$
is not diffeomorphic to $W$ for every compact connected smooth
$4$-manifold $W$ with the $B^4$-embedding property; compare
\cite[Corollary~20]{Ver}.

For instance, if $Y=T^3$, we can take $W=T^2\times B^2$ . Under the stated hypothesis on $\Sigma$ we
obtain the pair
\[
                T^2\times B^2,\qquad (T^2\times B^2)\#\Sigma .
\]
Only this application uses the nonembedding assertion of
\cite{X}. Both Theorems~\ref{thm:orient} and~\ref{thm:non} are
independent of it.

\subsection{Akbulut--Yasui caps}\label{subsec:caps}
For an integer $m$, let $U(m)$ denote the oriented disk bundle over
$S^2$ with Euler number $m$.
A \emph{Stein domain} is a compact regular sublevel set of a strictly
plurisubharmonic exhaustion of a complex surface, with its complex
orientation. Here an exhaustion is a proper function bounded below,
and strict plurisubharmonicity means that its complex Hessian is
positive definite. Write $c_1(A)$ for the first Chern class of the
complex tangent bundle of such a domain $A$.

\begin{lemma}[Akbulut--Yasui]\label{lem:caps}
There are compact simply connected oriented smooth $4$-manifolds
$P_0$ and $P_1$ with common connected boundary $Z$ which are
homeomorphic relative to $Z$, such that $P_0$ contains a smoothly
embedded sphere of square $-1$ and $P_1$ is a Stein domain.
\end{lemma}
\begin{proof}

 Take $X=U(-1)$, obtained from $B^4$ by attaching one $2$-handle
along the $(-1)$-framed unknot.
Then $b_2(X)=1$.
In \cite[\href{https://arxiv.org/pdf/1102.3049\#page=24}{\S9.1}]{AY},
Akbulut and Yasui explicitly affirm that
\cite[\href{https://arxiv.org/pdf/1102.3049\#page=18}{Theorem~5.16}]{AY}
applies to $U(m)_i^{(n)}$. We take $m=-1$ and $n=1$ and set
$P_i=U(-1)_i^{(1)}$ for $i=0,1$.
By \cite[\href{https://arxiv.org/pdf/1102.3049\#page=18}{Theorem~5.16(1)}]{AY},
$\pi_1(P_i)\cong\pi_1(X)=0$ and $H_0(\bd P_i)\cong H_0(\bd X)=\Z$,
since $\bd X$ is a circle bundle over $S^2$. Thus each $P_i$ is simply
connected and has connected boundary.
For the sphere of square $-1$ in $P_0$, see
\cite[\href{https://arxiv.org/pdf/1102.3049\#page=28}{proof outline following Remark~10.7}]{AY}.
The Stein structure on $P_1$ is given by
\cite[\href{https://arxiv.org/pdf/1102.3049\#page=18}{Theorem~5.16(3)}]{AY}.
By \cite[\href{https://arxiv.org/pdf/1102.3049\#page=18}{Theorem~5.16(2)}]{AY},
$P_0$ and $P_1$ are homeomorphic. In fact, by
\cite[\href{https://arxiv.org/pdf/1102.3049\#page=18}{Theorem~5.16(6)}]{AY}, $P_0$ and $P_1$ differ
by a cork twist in the interior \cite[\href{https://arxiv.org/pdf/1102.3049\#page=3}{Definition~2.1}]{AY}. Thus $P_0$ and $P_1$ are
homeomorphic relative to $Z$.
\end{proof}

We use the following form of the adjunction inequality. If $F$ is a
smoothly embedded closed connected oriented surface in the interior
of a Stein domain $A$ and $[F]\ne 0$ in $H_2(A)$, then
\begin{equation}\label{eq:adjunction}
             2g(F)-2\ \geq\ F\cdot F+\abs{\pair{c_1(A)}{[F]}} .
\end{equation}
Here $g(F)$ is the genus of $F$, $F\cdot F$ is its self-intersection
number and the brackets denote evaluation
on a homology class, see \cite[\href{https://arxiv.org/pdf/1102.3049\#page=5}{Theorem~3.4}]{AY} and
\cite[Theorem~13.3.8]{OS}; cf.\ \cite{AM}.

A finite oriented boundary connected sum of Stein domains admits a
Stein structure for which $c_1$ restricts to the original Chern
class on every summand. Indeed, join the domains by Stein $1$-handles
attached in boundary balls
\cite[p.~73, paragraph preceding Theorem~1.6.23]{ET}. The Stein
structure on each summand is unchanged, so $c_1$ restricts as claimed.

\begin{corollary}[Problem~4.6]\label{cor:pair}
Every nonempty closed orientable $3$-manifold $Y$ admits an absolutely exotic
pair of orientable fillings which are homeomorphic relative to $Y$.
\end{corollary}

\begin{proof}[Proof assuming Proposition~\ref{prop:main}]
Take $P_0,P_1$ from Lemma~\ref{lem:caps} and $N$ from
Proposition~\ref{prop:main}. Put $W_i=N\cup_Z P_i$. The homeomorphism
$P_0\to P_1$ extends by the identity on $N$, so $W_0$ and $W_1$ are
homeomorphic relative to $Y$.
 Since $P_0$ is a smooth submanifold of $W_0$,
$\Int W_0$ contains a sphere of square $-1$.
A diffeomorphism $W_0\to W_1$ would carry it to a sphere of square
$\pm1$ in $\Int W_1$. Lift it to $\wt W_1$. By
Proposition~\ref{prop:main}, $W_1$ has the $P_1$-embedding
property, where $P_1$ is oriented as a Stein domain. Hence a neighborhood of the lifted sphere
embeds in the interior of a boundary connected sum $A$ of
copies of the Stein domains $P_1$ and $B^4$. Therefore $A$ is a Stein
domain. The image $S$ of the embedded sphere still satisfies
$|S\cdot S|=1$.
In particular $[S]\ne 0$. Now \eqref{eq:adjunction} implies
\[
-2\geq S\cdot S+
\left|\langle c_1(A),[S]\rangle\right|
\geq S\cdot S\geq-1,
\]
which is impossible.
\end{proof}

The corollary also follows from Theorem~\ref{thm:orient}. We
include it since its proof uses only spheres.
 In
\S\ref{sec:infinite} we will need surfaces of positive genus. A surface
of positive genus in $W$ need not lift to $\wt W$. For this reason we
will define a genus invariant directly on the universal cover.

\section{Infinitely many fillings}\label{sec:infinite}

\subsection{A genus invariant}
For a connected orientable smooth $4$-manifold $W$ with boundary,
let $\mu(W)$ be the least genus of a smooth closed connected oriented
surface $F$ embedded in $\Int\wt W$ with $\abs{F\cdot F}=1$. Put
$\mu(W)=\infty$ if there is no such surface. The definition is
independent of the choice of orientation. A diffeomorphism of
connected manifolds lifts to a diffeomorphism of their universal
covers, so $\mu$ is a diffeomorphism invariant. It is a version
of the invariant used by Davis, Hayden, Huang, Ruberman and Sunukjian
\cite[proof of Theorem~4.1]{DHHRS} and named $\mu$ by Baykur
\cite[\S1]{Bay}, which uses all nonzero classes in place of
classes of square $\pm1$.

\subsection{The caps}
We will use the Stein domains $X_p$ of Akbulut and Yasui
\cite[\S\S2--3]{AYinf}, where $p$ runs through the positive even
integers. We record the information needed about them.
\begin{lemma}\label{lem:ayinf}
The manifolds $X_p$ are compact and simply connected, have connected
boundary and are mutually homeomorphic. There is a basis $T_p,S_p$
of $H_2(X_p)$ in which the intersection form and the evaluations of
the first Chern class are given by
\begin{equation}\label{eq:caps}
           \begin{pmatrix}0&1\\1&-1\end{pmatrix},\qquad
           \pair{c_1(X_p)}{T_p}=0,\qquad
           \pair{c_1(X_p)}{S_p}=-(p+1).
\end{equation}
\end{lemma}
\begin{proof}
Simple connectivity, the common boundary and the Stein structures
are stated in \cite[\S2]{AYinf}. The homeomorphism
assertion for even indices is \cite[Lemma~2.1(1)]{AYinf}.

As in \cite{AYinf}, we use the same symbol for the attaching circle
of a $2$-handle and for the $2$-handle, viewed as a generator of the
cellular chain group $C_2(X_p)$.
The $2$-handles $\alpha_p,\beta_p,\gamma_p$ in \cite[Figure~2]{AYinf} determine the basis $T_p=[\gamma_p]$, $R_p=[\alpha_p-p\beta_p]$
of $H_2(X_p)$
\cite[\href{https://arxiv.org/pdf/1208.1053\#page=3}{\S3}]{AYinf}.
As in \cite[\href{https://arxiv.org/pdf/1208.1053\#page=3}{\S3}]{AYinf}, put
$S_p=R_p+(p^2-p/2+1)\,T_p$. Then $T_p,S_p$ is a basis
in which the intersection form is given by the matrix in
\eqref{eq:caps} \cite[\href{https://arxiv.org/pdf/1208.1053\#page=3}{\S3}]{AYinf}.
The
rotation numbers of the attaching circles are $r(\alpha_p)=-1$, $r(\beta_p)=1$ and $r(\gamma_p)=0$ \cite[\href{https://arxiv.org/pdf/1208.1053\#page=3}{\S3}]{AYinf}.
By Gompf's formula \cite[\href{https://arxiv.org/pdf/1102.3049\#page=5}{Theorem~3.3}]{AY} they are
the values of the Chern cocycle on the three corresponding $2$-handles. Thus $c_1$
vanishes on $T_p$ and takes the value $-1-p$ on
$R_p$. Hence it takes the same value on $S_p$, which completes the proof of \eqref{eq:caps}.
\end{proof}

\subsection{Making the boundary identifications}
Given $Y$ as in the hypothesis of Theorem~\ref{thm:orient}, we will use the same $Z$ and the same cobordism $N$ between $Y$ and $Z$ for all caps.

All $X_p$ have the same oriented boundary, since the log transforms
of \cite[\href{https://arxiv.org/pdf/1208.1053\#page=2}{\S2}]{AYinf} are performed in the interior. Their
intersection forms are isomorphic and unimodular by
Lemma~\ref{lem:ayinf} and the $X_p$ are simply connected, so this boundary is a homology sphere. The $X_p$
are smooth, so their Kirby--Siebenmann invariants vanish. By Boyer
\cite[Theorem~0.7 and Proposition~0.8(i)]{Boy} they are therefore
homeomorphic by orientation preserving homeomorphisms. Put $X_*=X_2$.
Choose orientation preserving homeomorphisms
$h_p:X_p\to X_*$ for all positive even $p$. Write
$Z=\bd X_*$, and let $N$ be the cobordism of Proposition~\ref{prop:main}.

By \S\ref{subsec:PL} the map $h_p|_{\bd X_p}$ is isotopic to a
diffeomorphism $b_p$. Hence we can change the orientation preserving
homeomorphism $h_p$ in a collar neighborhood of $\bd X_p$ so that it
restricts to $b_p$ on $\bd X_p$.

Glue $X_p$ to the smooth cobordism $N$ by $b_p$. We obtain the
smooth fillings $W_p$.
The homeomorphisms $h_p$ and the identity on $N$ combine to homeomorphisms
$W_p\to W_*$ relative to $Y$. We orient $N$ so that along $Z$ its
boundary orientation is opposite to that of $X_*$. Since $b_p$
preserves the boundary orientations of the caps, all the $W_p$ now
have the prescribed Stein orientations on their caps.

\begin{proof}[Proof of Theorem~\ref{thm:orient}]
We claim that for each positive even $p$,
\begin{equation}\label{eq:mu}
                         1+p/2\ \leq\ \mu(W_p)\ <\ \infty .
\end{equation}
Since $X_p$ is simply connected, its interior lifts diffeomorphically
to each component over it in $\wt W_p$. Every integral $2$-class of a
connected oriented smooth $4$-manifold is represented by a smooth
closed connected oriented surface.
Such a representative of the basis class $S_p\in H_2(X_p)$ in the lifted cap has square $-1$ by Lemma~\ref{lem:ayinf}, so
$\mu(W_p)$ is finite.

Let now $F$ be any surface in the definition of $\mu(W_p)$,
i.e., a closed connected oriented surface in $\Int\wt W_p$ with
$F\cdot F=\pm1$.
By Proposition~\ref{prop:main}, $W_p$ has the $X_p$-embedding
property, where $X_p$ is oriented as a Stein domain. Hence a
neighborhood of $F$ embeds smoothly in the interior of a
finite boundary sum $A$ of copies of $X_p$ and balls. $A$ is
Stein since it is a boundary sum of Stein domains \cite[p.~73]{ET}. The self-intersection number of the copy $\tilde F$ of $F$ is still $1$ or $-1$. By Mayer--Vietoris along the joining balls,
$H_2(A)$ is the direct sum of the groups $H_2(X_p)$ of the caps.
On each summand $c_1(A)$ restricts to $c_1(X_p)$. Thus
\eqref{eq:caps} shows that $\pair{c_1(A)}{[\tilde F]}$ is a multiple of $p+1$.

The contributions from the caps cannot sum to zero, since
\[
             \pair{c_1(A)}{[\tilde F]}\equiv \tilde F\cdot\tilde F\equiv 1\pmod 2 .
\]
(Here $c_1(A)$ reduces mod $2$ to $w_2(A)$, which is characteristic.)
The Chern number is therefore a nonzero
multiple of $p+1$, so its absolute value is at least $p+1$.
As $[\tilde F]\ne 0$,
the adjunction inequality~\eqref{eq:adjunction} implies
\[
                2g(F)-2\ \geq\ -1+(p+1)=p .
\]
This proves~\eqref{eq:mu}.

Thus, by \eqref{eq:mu}, $\mu(W_p)\geq 1+p/2$ is finite and tends to infinity
as $p\to\infty$. So $\mu(W_p)$ takes infinitely many values, and fillings
with different values of $\mu$ are not diffeomorphic.
\end{proof}

\section{A cobordism and its first covering space}\label{sec:cover}

We begin the proof of Proposition~\ref{prop:main} by constructing
a cobordism $N$ between $Z$ and $Y$ and a covering $p:V\to N$.
Recall that the cap $P$ is the $4$-manifold we glue to $N$ along
$Z=\bd P$. We arrange that $p$ maps each component of $p^{-1}(Z)$
homeomorphically onto $Z$. We can then glue a copy of $P$ to each
such component. The resulting manifold $V(P)$ covers $W(P)=N\cup_Z P$.
In \S\ref{sec:embed} we study the universal cover of $V(P)$.

\subsection{Piecewise linear and smooth manifolds}\label{subsec:PL}
A map between polyhedra is
\emph{piecewise linear} (PL) if, for suitable triangulations, it maps
each simplex of the source linearly into a simplex of the target.
A PL manifold is a polyhedron locally PL
homeomorphic to Euclidean space or to a closed half-space of the
same dimension. We use locally finite triangulations. A PL ball or
sphere is PL homeomorphic to the standard one. A collar of a boundary
component $D$ is a product neighborhood parametrized by
$D\times[0,1)$ with $D\times\{0\}$ identified with $D$.

A smooth triangulation determines a PL structure on a smooth manifold.
A smooth structure inducing the specified PL structure is called a
\emph{compatible smoothing}. Smooth triangulations can be extended
from the boundary \cite[\S20, theorem of Whitehead]{MS}. We use
the following two consequences of the triangulation and smoothing
theorems.
\begin{enumerate}
\item A homeomorphism between PL $3$-manifolds is isotopic to a PL
homeomorphism.
\item A PL manifold of dimension at most four has a compatible smoothing, unique up to
isotopy. A compatible smoothing prescribed on its boundary can be
kept fixed.
\end{enumerate}
For (1) see \cite[Theorem~8.3A]{FQ}. For (2) see
\cite[Theorem~8.3B and the paragraph following it]{FQ}, applied to
smooth structures on a PL manifold. The fiber $\mathrm{PL}/\mathrm{O}$
in the classification there is $6$-connected
\cite[proof of Theorem~3.5(2), pp.~17--18]{FNOP}, so that both existence
and uniqueness hold relative to the boundary in dimensions at most four.
The statement applies to open manifolds as well
\cite[\S9.1, p.~67]{FNOP}.

Whenever we regard a smooth manifold as a PL manifold, we fix a
smooth triangulation and use the PL structure determined by this
triangulation.

We record explicitly how we use (2). Suppose that $O$ is open in
a smooth $4$-manifold and $f:O\to A$ is a PL homeomorphism onto an
open subset of a smooth $4$-manifold $A$. On $O$ we have its given
smoothing and also the pullback by $f$ of the smoothing of $A$.
The identity of the underlying space is isotopic to a diffeomorphism
$d$ from the first smoothing to the second. Consequently
\begin{equation}\label{eq:smooth}
                  f\circ d:O\longrightarrow A
\end{equation}
is a smooth embedding inducing the same homomorphism on homology
as $f$. In particular we can use this procedure on a neighborhood
of a compact surface without changing its image class.

We use these facts also when gluing two smooth manifolds along a
common boundary component $D$. Choose a smooth triangulation of $D$
and extend it to product triangulations of the two collars. These
triangulations agree on $D$ by construction. By the theorem of
Whitehead \cite[\S20]{MS}, they extend to smooth triangulations of
the remaining parts of the two manifolds. By the uniqueness part of
this theorem, on each part the resulting PL structure agrees with the
given one up to a PL homeomorphism isotopic to the identity.
This describes the PL structure of the smooth gluing.

In the proof of Proposition~\ref{prop:main} we equip $Y$ and $Z$ with the PL structures of
smooth triangulations and construct $N$ with PL boundary $Y\sqcup Z$.

By (2), $N$ has a compatible smoothing which restricts to the given
smooth structures on $Y$ and $Z$. We fix it. The cap $P$ is glued to
$N$ along $Z$ by a diffeomorphism. Thus $W(P)=N\cup_Z P$ is smooth and
contains $P$ as a smooth submanifold.

\subsection{The covering lemma}
Let $B$ be a closed $3$-manifold with connected components
$B_1,\ldots,B_s$. Eventually $B$ will be $Y\sqcup Z$. We call
$B_j\times\{0\}$ and $B_j\times\{1\}$ the \emph{lower boundary}
and the \emph{upper boundary} of $B_j\times I$, respectively.
For a $4$-ball the lower boundary is empty and the upper boundary
is the entire boundary.

\begin{lemma}[Covering lemma]\label{lem:cover}
There is a compact connected PL $4$-manifold $N$ with $\bd N=B$
and a connected covering $V\to N$ with the following properties.
\begin{enumerate}
\item If $B$ is orientable, then $N$ is orientable.
\item Each component of $\bd V$ maps homeomorphically to a component
of $B$.
\item The manifold $V$ is a locally finite union of compact PL
$4$-manifolds $D_1,D_2,\ldots$. The first manifold $D_1$ is a
$4$-ball. For $k>1$, $D_k$ is a $4$-ball or a product $B_j\times I$.
It meets $U_{k-1}=D_1\cup\cdots\cup D_{k-1}$ in a single PL $3$-ball
in the boundary of both manifolds.
\item A product
$B_j\times I$ meets the other $D_i$ only in its upper boundary
$B_j\times\{1\}$. The lower
boundaries $B_j\times\{0\}$ of the products are precisely the
components of $\bd V$.
\end{enumerate}
\end{lemma}

Put $U_k=D_1\cup\cdots\cup D_k$. We call the union of the lower
boundaries of $D_1,\ldots,D_k$ the \emph{lower boundary} of $U_k$.
The rest of $\bd U_k$ is its \emph{upper boundary}.

Local finiteness means that each point has a neighborhood meeting
only finitely many of the $D_i$. Thus every compact subset of
$\Int V$ lies in $\Int U_m$ for some $m$. Indeed, cover the compact
set by finitely many such neighborhoods in $\Int V$ and take $m$
to be the largest index encountered. The same argument applies
after we attach caps to some lower boundary components.

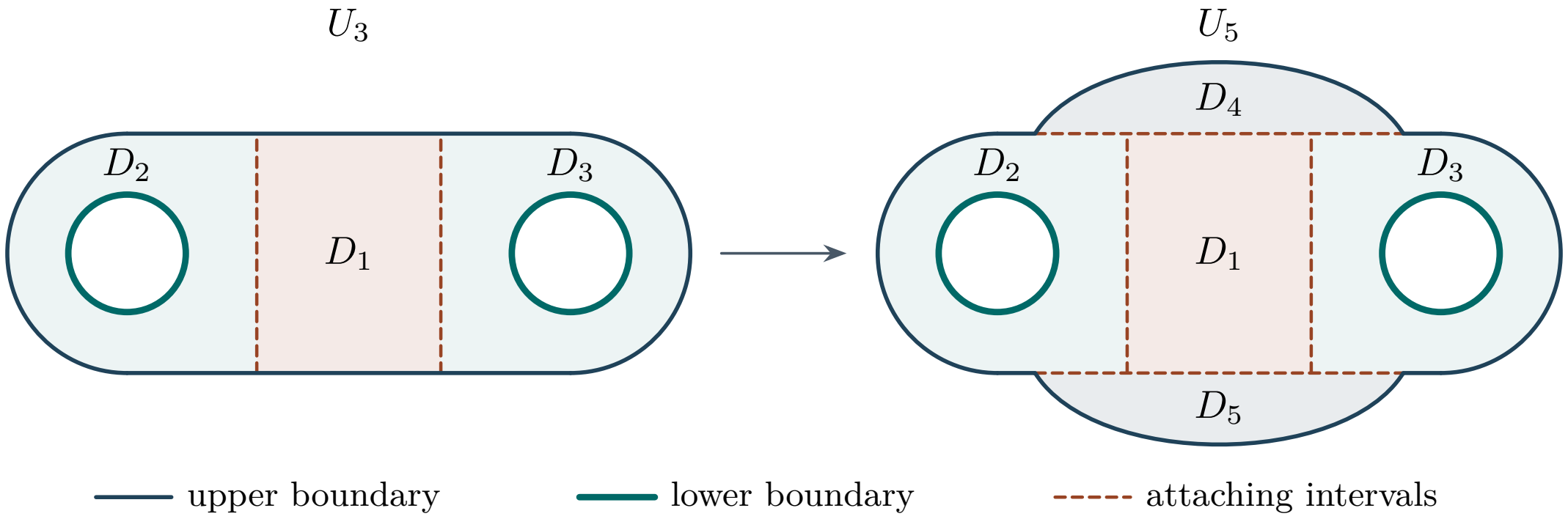
\begin{figure}[htb]
\centering
\begin{tikzpicture}[x=1cm,y=1cm,line cap=round,line join=round,
  topbd/.style={draw=navy,line width=1.05pt},
  bottombd/.style={draw=sea,line width=1.65pt},
  joinarc/.style={draw=clay,line width=.85pt,dash pattern=on 2.6pt off 1.8pt},
  every node/.style={font=\small,inner sep=1pt}]
\foreach \shift/\stage in {0/3,7.85/5}{
 \begin{scope}[xshift=\shift cm]
 \node at (0,2.06) {$U_{\stage}$};
 \fill[sea!7] (-2,1.08) arc[start angle=90,end angle=270,radius=1.08]
   --(2,-1.08) arc[start angle=-90,end angle=90,radius=1.08] --cycle;
 \fill[clay!11] (-.83,-1.08) rectangle (.83,1.08);
 \node at (0,0) {$D_1$};
 \foreach \sgn/\idx in {-1/2,1/3}{
   \draw[bottombd,fill=white] (2*\sgn,0) circle[radius=.53];
   \node at (2*\sgn,.8) {$D_{\idx}$};
   \draw[joinarc] (.83*\sgn,-1.08)--(.83*\sgn,1.08);
 }
 \draw[topbd] (-2,1.08) arc[start angle=90,end angle=270,radius=1.08];
 \draw[topbd] (2,-1.08) arc[start angle=-90,end angle=90,radius=1.08];
 \foreach \sign/\idx in {1/4,-1/5}{
  \begin{scope}[yscale=\sign]
   \ifnum\stage=3
      \draw[topbd] (-2,1.08)--(2,1.08);
   \else
      \fill[navy!10] (-1.66,1.08).. controls (-1.12,1.94) and (1.12,1.94)..(1.66,1.08)--cycle;
      \draw[joinarc] (-1.66,1.08)--(1.66,1.08);
      \draw[topbd] (-2,1.08)--(-1.66,1.08).. controls (-1.12,1.94) and (1.12,1.94)
        ..(1.66,1.08)--(2,1.08);
      \node at (0,1.39) {$D_{\idx}$};
   \fi
  \end{scope}
 }
 \end{scope}
}
\draw[-{Stealth[length=2.1mm]},slate,line width=.68pt] (3.36,0)--(4.49,0);
\begin{scope}[yshift=-2.2cm,every node/.style={anchor=west,font=\footnotesize,inner sep=1pt}]
 \draw[topbd] (-2.28,0)--(-1.6,0);
 \node at (-1.5,0) {upper boundary};
 \draw[bottombd] (2.08,0)--(2.76,0);
 \node at (2.86,0) {lower boundary};
 \draw[joinarc] (6.37,0)--(7.05,0);
 \node at (7.15,0) {attaching intervals};
\end{scope}
\end{tikzpicture}
\caption{A two-dimensional model of Lemma~\ref{lem:cover}. Attach the
annuli $D_2$ and $D_3$ to the disk $D_1$. Then attach two disks
$D_4$ and $D_5$ along intervals containing the remaining arcs of
$\bd D_1$. Now $D_1\subset\Int U_5$. The two green circles are the
lower boundaries of the annuli.}
\label{fig:stages}
\end{figure}

At the first stage $\bd U_1=\bd D_1$ is a $3$-sphere. By (4), every component
of $\bd V$ is the lower boundary of a product, and none of these
lower boundaries meets $D_1$. See \S\ref{subsec:corner}. Thus $D_1$ lies in $\Int V$. Since $D_1$ is
compact, for some finite stage $U_m$ we have
\[
                       D_1\subset\Int U_m .
\]
Figure~\ref{fig:stages} illustrates this observation in dimension two.

\subsection{Relative hyperbolization}\label{subsec:hyper}
Let $B$ be as in Lemma~\ref{lem:cover}. We now construct $N$
and $V$ and prove (1) and (2). We prove (3) and (4)
in the next section.

Choose a compact connected PL $4$-manifold $M$ bounding $B$. If $B$
is orientable we choose $M$ orientable. Such a choice is possible
since both the oriented and unoriented bordism groups in dimension
three vanish \cite[\S6.3, Remark~6.26]{Ran}. In other words, every
closed $3$-manifold bounds, and every oriented one bounds an oriented
manifold. Use connected sums in the interior to connect the components
of a bounding manifold if necessary.

Triangulate $M$. Then $B$ is a subcomplex. Let
$CB_j$ be the simplicial cone on the induced triangulation of $B_j$.
It has one new vertex, the cone point, joined to every simplex of
$B_j$. Form
\[
                       K=M\cup_B\coprod_{j=1}^s CB_j .
\]
This is a simplicial
complex, and each component of $B$ has its own
cone point. The \emph{link} of a
vertex $v$ of a simplicial complex consists of the simplices
disjoint from $v$ which together with $v$ span a simplex.
The \emph{closed star} of $v$ is the union of the closed simplices
containing $v$. It is a closed neighborhood of $v$ and the cone on the
link. The link of the $j$-th cone point in $K$ is $B_j$.

A \emph{cube complex} is obtained by gluing cubes $[0,1]^r$ along
faces by isometries. A face is given by setting some coordinates
equal to $0$ or $1$. For instance, glue opposite sides of a square
by translations to obtain a torus
\cite[\href{https://www.math.utah.edu/pcmi12/lecture_notes/sageev.pdf\#page=7}{Lecture~1, \S1.1}]{Sag}.

The cubical hyperbolization of Davis and Januszkiewicz
\cite[\href{https://webhomes.maths.ed.ac.uk/~v1ranick/papers/davisjanu.pdf\#page=31}{\S4c}]{DJ} produces a connected finite cube complex $H=H(K)$ and a map
$c:H\to K$ with the following properties
\cite[\href{https://people.math.osu.edu/davis.12/papers/djw-01.pdf\#page=2}{(1), (3), (4)}
and \href{https://people.math.osu.edu/davis.12/papers/djw-01.pdf\#page=3}{\S2}]{DJW}.
\begin{enumerate}
\item $H$ is nonpositively curved in the sense of \S\ref{subsec:order}.
\item For each cone point in $K$ there is a corresponding vertex $q_j$ of
$H$ with link a subdivision of $B_j$. Away from these vertices $H$
is a PL $4$-manifold without boundary.
\item The map $c:H\to K$ induces surjections on integral homology
groups and on fundamental groups.
\end{enumerate}
For the local description in (2) see also
\cite[\href{https://webhomes.maths.ed.ac.uk/~v1ranick/papers/davisjanu.pdf\#page=10}{Lemma~1e.1}]{DJ} and \cite[\href{https://people.math.osu.edu/davis.12/papers/djw-01.pdf\#page=3}{Remark~2.1}]{DJW}. For (3) see also \cite[\href{https://webhomes.maths.ed.ac.uk/~v1ranick/papers/davisjanu.pdf\#page=8}{Lemma~1c.1}]{DJ}.

Bisect each cube twice in every coordinate direction. This adds
vertices other than the $q_j$, preserves (1) and leaves the old
links unchanged. Now the cubes embed and any two that meet
intersect in a common face \cite[\href{https://arxiv.org/pdf/1009.1540\#page=31}{Remark~C.7},
\href{https://arxiv.org/pdf/1009.1540\#page=33}{Theorem~C.9 and Corollary~C.11}]{Lea}.
This also holds in the universal cover.

Remove a small open cone about each $q_j$ as in \S\ref{subsec:corner}.
The resulting \emph{relative hyperbolization} $N=J(M,B)$ has boundary
$B$ \cite[\href{https://people.math.osu.edu/davis.12/papers/djw-01.pdf\#page=3}{\S2}]{DJW}.
It is connected since we can replace a path through a deleted cone
by one in its connected link.

\begin{proof}[Proof of Lemma~\ref{lem:cover} (1--2)]\leavevmode\par\nobreak
\noindent\emph{(1) Orientability of $N$.} If $B$ is orientable, then $M$
is orientable by construction. Thus
\[
 H_4(N,\bd N)\ \cong\ H_4(H)\ \xrightarrow{\ c_*\ }\ H_4(K)
                 \ \cong\ H_4(M,B)\ \cong\ \Z .
\]
The surjectivity of $c_*$ implies $H_4(N,\bd N)\ne 0$, so $N$ is orientable.

\smallskip
\noindent\emph{(2) The covering $V\to N$.}
Let $\pi:T\to H$ be the universal covering and let $V=\pi^{-1}(N)$.
Each closed cone neighborhood is contractible. Its preimage is
therefore a disjoint union of copies of that neighborhood. In
particular each component over its boundary maps homeomorphically
onto the boundary. Moreover $\pi_1(N)\to\pi_1(H)$ is surjective by
the van Kampen theorem, since $H$ is obtained by coning off connected
boundary components. The components
of $V$ correspond to the cosets of the image of $\pi_1(N)$ in
$\pi_1(H)$. Hence $V$ is connected
\cite[\S\S1.2--1.3]{Hat}.
\end{proof}

\section{How the manifolds fit together}\label{sec:blocks}

We now prove (3) and (4) of Lemma~\ref{lem:cover}. We will cut $V$
into $4$-balls and products $B_j\times I$, leaving the lower boundaries
$B_j\times\{0\}$ free for the caps. We order the manifolds so that each one after the first meets
the union of its predecessors in a \emph{single} $3$-ball.

\subsection{The order of the vertices}\label{subsec:order}
To see the \emph{link} $L_v$ of a vertex $v$, cut off the corner at $v$
in each cube containing it. The vertices of $L_v$ are the midpoints of
the edges incident to $v$. In a square containing $v$, the midpoints of the two
edges through $v$ span a segment of $L_v$.
In a $3$-cube the three midpoints span a triangle. In general, the $r$
midpoints in an $r$-cube span an $(r-1)$-simplex. These simplices form
$L_v$. In Figure~\ref{fig:corners} the four squares at $v$ contribute the four
edges of $L_v$.

A simplicial complex is a \emph{flag complex} if every finite set of
pairwise adjacent vertices spans a simplex.

Following Sageev \cite[\href{https://www.math.utah.edu/pcmi12/lecture_notes/sageev.pdf\#page=8}{Definition~1.2}]{Sag},
we call a cube complex \emph{nonpositively curved} if the link $L_v$ of every vertex $v$ is a flag simplicial complex.
It is \emph{$\mathrm{CAT}(0)$} if, in addition, it is simply connected.

The cubical hyperbolization $H=H(K)$ is nonpositively curved \cite[\href{https://people.math.osu.edu/davis.12/papers/djw-01.pdf\#page=2}{p.~536, (1)}]{DJW}.
Thus each link $L_v$ is a flag simplicial complex, and this remains true after the two
cubical subdivisions \cite[\href{https://arxiv.org/pdf/1009.1540\#page=33}{Theorem~C.9 and its proof}]{Lea}.
For each vertex $v$ of $T$, the covering $\pi:T\to H$ identifies $L_v$
with $L_{\pi(v)}$. Since $T$ is simply connected, it is $\mathrm{CAT}(0)$.

Choose a vertex $o$ of $T$ which does not lie over any cone point $q_j$. The
\emph{height} $h(v)$ is the least number of edges in a path from $o$
to $v$. Take the vertices in order of increasing height. Vertices at the same height are ordered arbitrarily.
Each height occurs only finitely often since $T$ is locally finite.
An edge out of $v$ is \emph{descending} if it leads to a vertex of
smaller height.
The midpoint of such an edge is a \emph{descending direction} at $v$.

We use two facts about $\mathrm{CAT}(0)$ cube complexes.
\begin{enumerate}
\item \textbf{In the cube complex $T$.} \emph{If a cube $Q$ contains $v$ and an earlier vertex, it contains
a descending edge at $v$.} Indeed, $Q$ has a unique vertex $w$ of least height \cite[\href{https://msp.org/agt/2007/7-1/agt-v7-n1-p12-s.pdf\#page=8}{Lemma~6}]{Sco}.
Thus $w$ comes first in $Q$. By assumption
$v$ is not first, so $v\ne w$. Take a shortest edge path in $Q$ from $v$ to $w$. Its first edge lowers the height by one \cite[\href{https://msp.org/agt/2007/7-1/agt-v7-n1-p12-s.pdf\#page=11}{pp.~295--296}]{Sco}.
\item \textbf{In the link $L_v$.} \emph{The descending directions at $v\ne o$ span a nonempty
simplex $\sigma_v$ of $L_v$.} Indeed, all descending edges at $v$
lie in one cube of $T$ \cite[\href{https://msp.org/agt/2007/7-1/agt-v7-n1-p12-s.pdf\#page=12}{Lemma~7}]{Sco}.
Their midpoints therefore span a simplex in $L_v$.
There is at least one descending edge, namely the first edge of a
shortest path from $v$ to $o$. So $\sigma_v$ is nonempty.
\end{enumerate}

In Figure~\ref{fig:corners} the lower left square $Q$ has vertices of
heights $0,1,1,2$. Its lowest vertex is $w=o$. The two edges of $Q$
at $v$ are descending. In $L_v$ these edges correspond to the vertices $x$ and
$y$, and $Q$ corresponds to the edge $\sigma_v=[x,y]$.

\subsection{Closed stars and their truncations}\label{subsec:corner}
Divide a square into four equal squares and assign each vertex its quarter. More generally, bisect each coordinate interval of an $r$-cube of $T$.
This produces $2^r$ smaller cubes, one at each vertex. The divisions
agree on common faces.

We now triangulate $T$ by the following rule \cite[\href{https://arxiv.org/pdf/0705.3386\#page=5}{Definition~2.3}]{Hag}.
For each chain of cubes
\[
                  F_0\subsetneq F_1\subsetneq\cdots\subsetneq F_r,
\]
take the $r$-simplex spanned by their centers. Vertices count as $0$-cubes.
We call this triangulation the \emph{barycentric subdivision} $\sd T$.
For $\sd L_v$ we use chains of simplices and their barycenters.

\begin{figure}[!htb]
\centering
\begin{tikzpicture}[x=1cm,y=1cm, line cap=round,line join=round,
  every node/.style={font=\small,inner sep=1pt},
  side/.style={draw=navy,line width=.92pt},
  old/.style={draw=clay,line width=2.2pt},
  dirnode/.style={circle,fill=navy,inner sep=2.2pt},
  lowdir/.style={circle,fill=clay,inner sep=2.5pt},
  mid/.style={circle,fill=white,draw=navy,inner sep=1.65pt,line width=.85pt},
  last/.style={mid,draw=clay,line width=1.05pt}]
\begin{scope}[shift={(0,0)}]
 \fill[navy!10] (-1.68,1.68)--(-.84,1.68)--(-.84,-.84)--
              (1.68,-.84)--(1.68,-1.68)--(-1.68,-1.68)--cycle;
 \fill[sea!15] (-.84,-.84) rectangle (.84,.84);
 \foreach \a in {-.84,.84}{
    \draw[slate!65,densely dashed] (\a,-1.68)--(\a,1.68) (-1.68,\a)--(1.68,\a);}
 \foreach \a in {-1.68,0,1.68}{
    \draw[navy,semithick] (\a,-1.68)--(\a,1.68) (-1.68,\a)--(1.68,\a);}
 \draw[sea,thick] (-.84,.84)--(.84,.84)--(.84,-.84);
 \draw[old] (-.84,.84)--(-.84,-.84)--(.84,-.84);
 \draw[sea,line width=1.1pt,dash pattern=on .65pt off 2pt] (0,0)--(-.84,-.84);
 \node[lowdir] at (-.84,-.84) {};
 \node[below left=2pt,clay] at (-.84,-.84) {$b$};
 \foreach \a/\b/\h in {-1/-1/0,-1/0/1,-1/1/2,0/-1/1,0/1/3,1/-1/2,1/0/3,1/1/4}{
    \node[circle,draw=navy,fill=white,text=navy,minimum size=.39cm] at (1.68*\a,1.68*\b) {$\h$};}
 \node[circle,fill=sea,text=white,minimum size=.40cm] at (0,0) {$2$};
 \node[above right=6pt,sea] at (0,0) {$v$};
 \node[below left=4pt] at (-1.68,-1.68) {$o$};
 \node[navy] at (-1.305,-1.265) {$Q$};
 \node[lowdir] at (-.84,0) {};
 \node[lowdir] at (0,-.84) {};
 \node[above right=3pt,clay] at (-.84,0) {$x$};
 \node[above right=3pt,clay] at (0,-.84) {$y$};
 \node[last] at (-.84,.84) {}; \node[last] at (.84,-.84) {};
 \node[navy] at (0,2.32) {Four squares of $T$};
\end{scope}
\begin{scope}[xshift=5.15cm]
 \node[navy] at (0,2.32) {The link $L_v$};
 \draw[side] (-1.44,0)--(0,1.44)--(1.44,0)--(0,-1.44);
 \draw[old] (-1.44,0)--(0,-1.44);
 \node[lowdir,label={[clay]left:$x$}] at (-1.44,0) {};
 \node[lowdir,label={[clay]below:$y$}] at (0,-1.44) {};
 \node[dirnode] at (0,1.44) {}; \node[dirnode] at (1.44,0) {};
 \node[clay] at (-.34,-.32) {$\sigma_v$};
\end{scope}
\begin{scope}[xshift=10.05cm]
 \node[navy] at (0,2.32) {The base $\sd L_v$};
 \draw[side] (-1.36,1.36)--(1.36,1.36)--(1.36,-1.36);
 \draw[old] (-1.36,1.36)--(-1.36,-1.36)--(1.36,-1.36);
 \node[lowdir,label={[clay]left:$x$}] at (-1.36,0) {};
 \node[lowdir,label={[clay]below:$y$}] at (0,-1.36) {};
 \node[dirnode] at (0,1.36) {}; \node[dirnode] at (1.36,0) {};
 \node[last] at (-1.36,1.36) {}; \node[last] at (1.36,-1.36) {};
 \node[mid] at (1.36,1.36) {}; \node[last] at (-1.36,-1.36) {};
\end{scope}
\end{tikzpicture}
\caption{The numbers are heights. No star is truncated. Take $v$ last among the vertices of
height $2$. The stars of the vertices preceding $v$ are gray and $C_v$ is green. The
descending directions $x$ and $y$ span the edge $\sigma_v$. Their
closed stars form the red attaching arc. The star of each of the other
two vertices of height $2$ meets $C_v$ only at an endpoint of this arc.}
\label{fig:corners}
\end{figure}
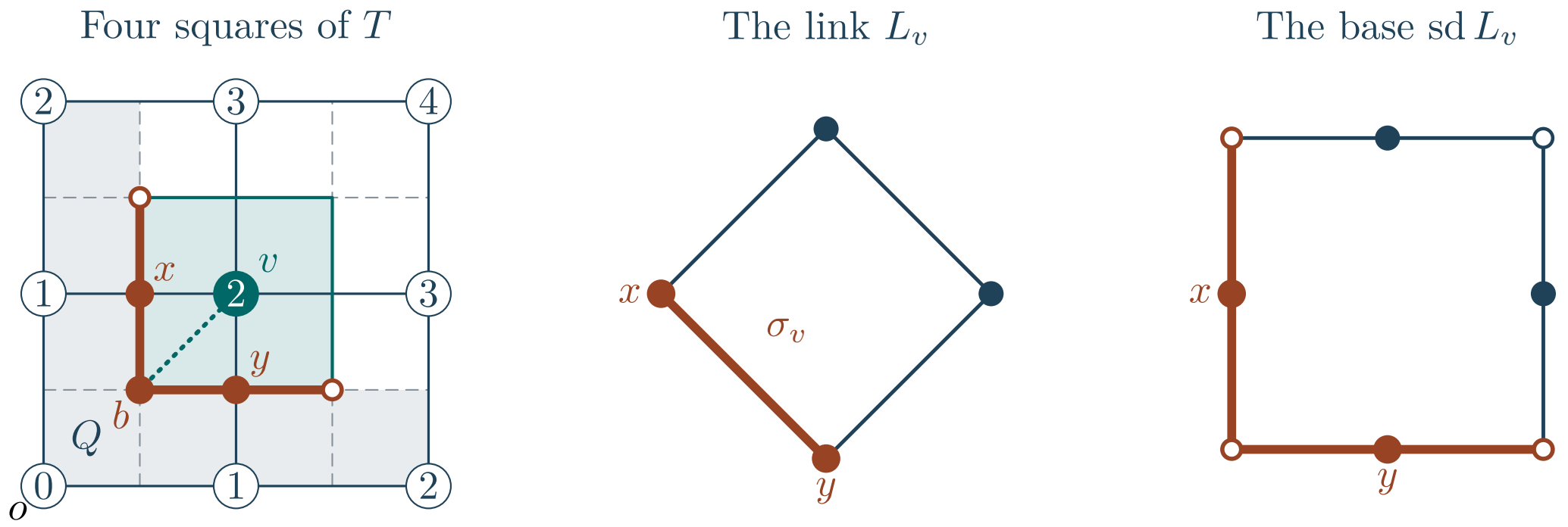

The \emph{closed star} $C_v$ of $v$ in $\sd T$ is the union of the
closed simplices containing $v$. In the lower left square $Q$ of Figure~\ref{fig:corners}, let $b$ be the center.
Each of the two edges $e$ of $Q$ at $v$ determines a chain
$\{v\}\subsetneq e\subsetneq Q$. The corresponding triangles $vxb$ and $vyb$
form the quarter of $Q$ at $v$. Notice that
\begin{center}
\emph{the simplex of the chain $F_0\subsetneq\cdots\subsetneq F_r$ lies in $C_v$ if and only if $v\in F_0$.}
\end{center}
Indeed, this is exactly when we can start the chain with $\{v\}$.

A chain starting with $\{v\}$ continues with cubes of positive dimension
through $v$. Replacing each of these cubes by the simplex of its directions
at $v$ produces a chain in $L_v$, and conversely. Thus $C_v$ is a cone on
$\sd L_v$.

The base consists of the simplices of $C_v$ which do not contain $v$.
For these simplices the first cube $F_0$ has positive dimension.
Now take any simplex of $\sd T$. Choose a vertex $v$ of $F_0$. The simplex lies in $C_v$.
If it belongs to two distinct stars $C_u$ and $C_v$, then $F_0$
contains both $u$ and $v$, so it has positive dimension.
Thus the closed stars $C_v$ cover $T$ and meet only along their bases.

Put $D_v=C_v\cap V$. We now specify the open cones removed in \S\ref{subsec:hyper}. In the closed star of
$q_j$ in $\sd H$, cut each segment from $q_j$ to the base at its midpoint.
Keep the half from the midpoint to the base, including both endpoints.
Lift this cut to each vertex over $q_j$. Since the part removed
misses the base, it misses every other star.

If $v$ does not lie over any cone point $q_j$, then $L_v$ is a
PL $3$-sphere. Indeed, $H$ is a PL $4$-manifold near $\pi(v)$.
Hence for such a vertex $v$, the star $D_v=C_v$ is a PL $4$-ball,
being a cone on a PL $3$-sphere.

Suppose now that $\pi(v)=q_j$. The covering identifies $L_v$ with the
link of $q_j$, a subdivision of $B_j$ \cite[\href{https://people.math.osu.edu/davis.12/papers/djw-01.pdf\#page=3}{\S2}]{DJW}. Thus the base of $C_v$
is a copy of $B_j$. We call the part $D_v$ of $C_v$ between the cut
and the base the \emph{truncated star} of $v$. It is PL homeomorphic to
$B_j\times I$.

Consider first an edge $\tau$ of the base. The cone on $\tau$ is a
triangle. The cut leaves a trapezoid. Divide it into eight triangles as shown and map each linearly onto its counterpart in the rectangle.

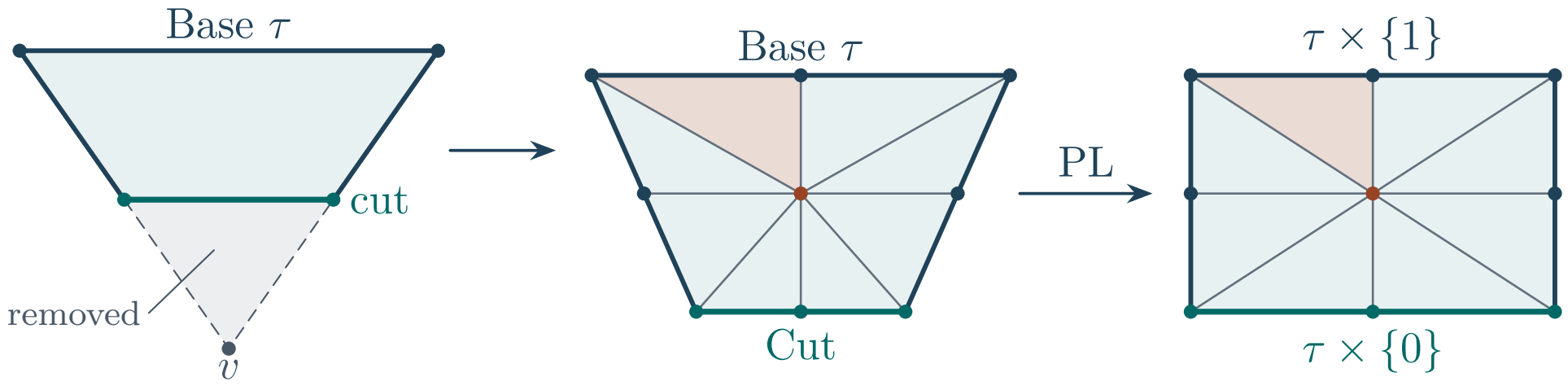
\begin{center}
\begin{tikzpicture}[x=1cm,y=1cm,line cap=round,line join=round,
  every node/.style={font=\small,inner sep=1.6pt},
  rim/.style={navy,line width=1.1pt},
  rimcut/.style={sea,line width=1.35pt},
  ray/.style={slate!85,line width=.5pt},
  dot/.style={circle,fill=navy,inner sep=1.15pt},
  lowdot/.style={dot,fill=sea},
  change/.style={-{Stealth[length=2.1mm]},navy,line width=.7pt}]
\begin{scope}
  \fill[slate!10] (0,-1.21)--(-.85,0)--(.85,0)--cycle;
  \fill[sea!9] (-.85,0)--(-1.7,1.21)--(1.7,1.21)--(.85,0)--cycle;
  \draw[slate,densely dashed] (-.85,0)--(0,-1.21)--(.85,0);
  \draw[rim] (-.85,0)--(-1.7,1.21)--(1.7,1.21)--(.85,0);
  \draw[rimcut] (-.85,0)--(.85,0);
  \node[navy,above] at (0,1.25) {Base $\tau$};
  \node[sea,right=2pt] at (.85,0) {cut};
  \node[below,slate] at (0,-1.24) {$v$};
  \node[dot,fill=slate] at (0,-1.21) {};
  \node[dot] at (-1.7,1.21) {}; \node[dot] at (1.7,1.21) {};
  \node[lowdot] at (-.85,0) {}; \node[lowdot] at (.85,0) {};
  \node[slate,font=\scriptsize,left] (tip) at (-.65,-.92) {removed};
  \draw[slate,thin] (tip.east) --(-.12,-.41);
\end{scope}
\draw[change] (1.80,.40)--(2.66,.40);
\foreach \shift/\lo/\hi in {4.65/.85/1.7,9.30/1.48/1.48}{
  \begin{scope}[xshift=\shift cm]
    \pgfmathsetmacro{\halfwidth}{(\lo+\hi)/2}
    \fill[sea!9] (-\lo,-.91)--(-\hi,1.01)--(\hi,1.01)--(\lo,-.91)--cycle;
    \fill[clay!19] (0,.05)--(-\hi,1.01)--(0,1.01)--cycle;
    \foreach \p in {(-\hi,1.01),(0,1.01),(\hi,1.01),(-\halfwidth,.05),
                    (\halfwidth,.05),(-\lo,-.91),(0,-.91),(\lo,-.91)}
      \draw[ray] (0,.05)--\p;
    \draw[rim] (-\lo,-.91)--(-\hi,1.01)--(\hi,1.01)--(\lo,-.91);
    \draw[rimcut] (-\lo,-.91)--(\lo,-.91);
    \foreach \p in {(-\hi,1.01),(0,1.01),(\hi,1.01),(-\halfwidth,.05),(\halfwidth,.05)}
      \node[dot] at \p {};
    \foreach \p in {(-\lo,-.91),(0,-.91),(\lo,-.91)}
      \node[lowdot] at \p {};
    \node[dot,fill=clay] at (0,.05) {};
  \end{scope}
}
\node[navy,above] at (4.65,1.07) {Base $\tau$};
\node[sea,below] at (4.65,-.99) {Cut};
\draw[change] (6.43,.05)--(7.51,.05) node[midway,above=2pt] {PL};
\node[navy,above] at (9.30,1.07) {$\tau\times\{1\}$};
\node[sea,below] at (9.30,-.99) {$\tau\times\{0\}$};
\end{tikzpicture}
\end{center}

In general, take a simplex $\tau$ of the base. Match its copy at the
cut with $\tau\times\{0\}$, its copy at the base with $\tau\times\{1\}$,
and the part of the cone between them with the prism $\tau\times I$.
The side faces come from the faces of $\tau$. For instance, the two
sloping sides of the trapezoid come from the endpoints of the edge.

This matches the faces of the truncated cone with those of the prism
and preserves inclusions in both directions. Thus the chains of faces
correspond. These chains determine the simplices of the barycentric subdivisions.
Send the barycenter of each face to the barycenter of the corresponding
face and extend linearly over each simplex \cite[\href{https://webhomes.maths.ed.ac.uk/~v1ranick/papers/rsplx.pdf\#page=28}{Lemma~2.18 and its proof, p.~20}]{RS}. On a common face
the maps agree since they agree at every vertex of its subdivision.
Together they form a PL homeomorphism $D_v\cong B_j\times I$.

The cut produces the lower boundary $B_j\times\{0\}$. In either case
the upper boundary of $D_v$ is $\sd L_v$. Thus the $D_v$ cover $V$
and meet only along upper boundaries. The lower boundaries are
precisely the components of $\bd V$.

\begingroup\linespread{1.025}\selectfont\setlength{\parskip}{1.2pt plus .3pt}
\hypersetup{linkcolor=black,citecolor=black,urlcolor=black}
\subsection{Assembling \texorpdfstring{$V$}{V}}\label{subsec:attach}
Order the vertices $v_1=o,v_2,\ldots$ of $T$ as in \S\ref{subsec:order}. Put
\[
    D_k=D_{v_k},\qquad U_k=D_1\cup\cdots\cup D_k\quad(k\ge1),\qquad
    A_k=D_k\cap U_{k-1}\quad(k>1).
\]
Here $D_i$ is the closed star $C_{v_i}$, truncated if $v_i$ lies over a cone point $q_j$ (\S\ref{subsec:corner}).

Write $\bd_+$ for the upper boundary. For $U_k$ this is $\bd U_k$ with
the lower boundaries of the products omitted. We will show that $A_k$
is a single PL $3$-ball in both $\bd_+D_k$ and $\bd_+U_{k-1}$.

Fix $k>1$ and put $v=v_k$. To find $A_k$ it suffices to consider the
neighbors of $v$ of smaller height. In Figure~\ref{fig:corners}, for example,
the two stars $D_i$ of the vertices of height $1$ already cover the red
arc. The star of the vertex $o$ meets the arc only at $b$. The stars of
the other two vertices of height $2$ each meet the arc at just one
endpoint.

Recall from \S\ref{subsec:order} that $\sigma_v$ is the nonempty simplex
of $L_v$ spanned by the descending directions at $v$.

\begin{lemma}\label{lem:attaching-ball}
In the upper boundary $\sd L_v$ of $D_k$, $A_k$ is the union of the closed
stars in $\sd L_v$ of the vertices of $\sigma_v$. In particular, $A_k$ is a PL $3$-ball
even when $v$ lies over a cone point $q_j$.
\end{lemma}

\begin{proof}
Let $u$ be any vertex of $T$ other than $v=v_k$.
The closed stars $C_v$ and $C_u$ in $\sd T$ meet only
along their bases $\sd L_v$ and $\sd L_u$. Both bases lie in $V$ even if a star is truncated, so
$D_v\cap D_u=C_v\cap C_u$. Let $\tau$ be the simplex of $\sd T$ given by
a chain of cubes $F_0\subsetneq\cdots\subsetneq F_r$. By \S\ref{subsec:corner},
\[
  \tau\subseteq D_v\cap D_u
  \quad\Longleftrightarrow\quad
  u\text{ and }v\text{ are vertices of }F_0.
\]

\emph{One descending edge.} Let $e=[v,w]$ be a descending edge with
midpoint $x$. Since $h(w)<h(v)$, $D_w$ lies in $U_{k-1}$.
Thus $D_v\cap D_w\subseteq A_k$. We claim that $D_v\cap D_w$ is the
closed star of $x$ in $\sd L_v$.

A cube containing $v$ and $w$ contains the whole edge $e$. Thus
$D_v\cap D_w$ consists of the simplices for which $e\subseteq F_0$.

In $\sd L_v$ the simplices with vertex $x$ are precisely those whose
chains begin with $e$. Indeed, $x$ is the center of $e$ and all cubes
in the chain have positive dimension. Taking a face amounts to deleting
terms of the chain, so the first cube still contains $e$. Conversely,
if $e\subseteq F_0$, the chain either starts with $e$ or can be extended
by inserting $e$ before $F_0$. In either case $\tau$ is a face of a
simplex with vertex $x$.

\emph{The intersection with $U_{k-1}$.} Take a simplex of $D_k\cap D_i$ with $i<k$.
Its first cube $F_0$ contains $v$ and $v_i$. By (1) of \S\ref{subsec:order},
$F_0$ contains a descending edge $[v,w]$, even if $h(v_i)=h(v)$.
Thus the simplex lies in $D_v\cap D_w$, the closed star of the
midpoint of $[v,w]$. This proves the asserted description of $A_k$.

Since $\sigma_v$ is a full subcomplex of $L_v$, $A_k$ is a regular neighborhood of
$\sigma_v$ in $L_v$ \cite[\href{https://people.math.osu.edu/davis.12/exotic.pdf\#page=9}{proof of Lemma~7.1, p.~9}]{Dav}. The simplex $\sigma_v$ collapses to a point
\cite[\href{https://webhomes.maths.ed.ac.uk/~v1ranick/papers/rsplx.pdf\#page=48}{Examples of collapses~(1), p.~40}]{RS}. By \S\ref{subsec:corner}, $L_v$ is a $3$-sphere or a subdivision of $B_j$.
Both are closed PL $3$-manifolds, so $A_k$ is a PL $3$-ball \cite[\href{https://webhomes.maths.ed.ac.uk/~v1ranick/papers/rsplx.pdf\#page=49}{Corollary~3.27, p.~41}]{RS}.
\end{proof}

\begin{proof}[Completion of the proof of Lemma~\ref{lem:cover}]
Since $o$ does not lie over any cone point, $U_1=D_o$ is a PL $4$-ball
with upper boundary $S^3$. Suppose that $U_{k-1}$ is a PL $4$-manifold
with connected upper boundary.

By Lemma~\ref{lem:attaching-ball}, $A_k$ is a PL $3$-ball in $\bd_+D_k$.
We show that this attaching ball also lies in $\bd_+U_{k-1}$.
Take $p\in A_k$. Every neighborhood of $p$ in $V$ contains interior
points of $D_k$, all outside $U_{k-1}$.
Since $\Int U_{k-1}$ is open in $V$ by invariance of domain \cite[\href{https://pi.math.cornell.edu/~hatcher/AT/ATch2.pdf\#page=76}{Theorem~2B.3, p.~172}]{Hat},
we have $p\in\bd U_{k-1}$. By \S\ref{subsec:corner}, $D_k$ misses the lower
boundaries of $D_1,\ldots,D_{k-1}$. Hence $p\in\bd_+U_{k-1}$.

Gluing along $A_k$ produces the boundary connected sum
$U_k=U_{k-1}\nat D_k$, a PL $4$-manifold \cite[\mbox{Corollaries}~\href{https://webhomes.maths.ed.ac.uk/~v1ranick/papers/rsplx.pdf\#page=43}{3.14} and~\href{https://webhomes.maths.ed.ac.uk/~v1ranick/papers/rsplx.pdf\#page=34}{2.26}]{RS}. Its upper
boundary is the connected sum
\[
   \bd_+U_k=\bd_+U_{k-1}\mathbin{\#}\bd_+D_k .
\]
Since both summands are connected, so is $\bd_+U_k$, as needed in \S\ref{subsec:move}.

By \S\ref{subsec:corner}, the lower boundaries of the products are the components of $\bd V$.
Finally, every point of $T$ has a neighborhood meeting only finitely
many cubes. It meets $D_i$ only if $v_i$ is a vertex of one of these cubes. Thus $V=\bigcup_k D_k$ is a locally finite union.
\end{proof}

\endgroup
\hypersetup{linkcolor=navy,citecolor=sea,urlcolor=sea}
\hypersetup{linkcolor=black,citecolor=black,urlcolor=black}
\section{The second covering space}\label{sec:embed}

Let $Y$ be the closed $3$-manifold we wish to fill. We allow $Y$ to be
disconnected or nonorientable. Let $Z$ be a closed connected orientable
$3$-manifold and put $B=Y\sqcup Z$.

For this $B$, Lemma~\ref{lem:cover} provides a cobordism $N$ from $Z$ to $Y$
and a connected covering $p\colon V\to N$.

Let $P$ be a compact simply connected PL $4$-manifold with boundary $Z$.
Recall that $W(P)=N\cup_Z P$. Since each lift of $Z$ in $V$ maps
homeomorphically onto $Z$, we may attach a copy of $P$ along each such
lift. Denote the resulting covering by $s:V(P)\to W(P)$. We take $r$ to
be the universal covering of $V(P)$.
\[
            \wt W(P)\ \xrightarrow{\ r\ }\ V(P)\
                 \xrightarrow{\ s\ }\ W(P).
\]
Then $s\circ r$ is a universal covering of $W(P)$.

Recall the embedding property required in Proposition~\ref{prop:main}. Given
a compact set $K\subset\Int\wt W(P)$, we must find an open neighborhood
of $K$ that embeds smoothly in the interior of a finite oriented boundary
connected sum of copies of $P$ and $B^4$, with orientations as in
Proposition~\ref{prop:main}.

For each component $Y_j$ of $Y$, the manifold $V(P)$ also contains copies
of $Y_j\times I$. Such a product need not embed in a $4$-ball. For example,
$\mathbb{RP}^3\times I$ does not embed in $B^4$,
although its universal cover $S^3\times I$ is a collar of $\bd B^4$.
Indeed, an embedding would restrict to a locally flat embedding of
the middle slice $\mathbb{RP}^3\times\{1/2\}$ in $S^4$. By Hantzsche's
theorem, the torsion subgroup of the first integral homology of such a
slice is of the form $G\oplus G$ \cite[\S2.3]{Hil}. Here it is $\Z/2$.

\subsection{The finite stages}
Recall from \S\ref{subsec:attach} that $U_k=D_1\cup\cdots\cup D_k$ is
the union of the first $k$ pieces of $V$. By Lemma~\ref{lem:cover}(3),
each $D_i$ is a $4$-ball or a product $B_j\times I$, where $B_j$ is a
connected component of $B=Y\sqcup Z$. Since $Z$ is connected, it is one
of the $B_j$.

The copies of $Z\times I$ arise when we truncate the closed stars of the
vertices lying over the cone point corresponding to $Z$
(\S\ref{subsec:corner}). Their lower boundaries $Z\times\{0\}$ are
precisely the lifts of $Z$ in $V$. A given $U_k$ may contain no such
piece. For instance, $U_1=D_1$ is a $4$-ball.

To obtain $U_k(P)$ from $U_k$, attach a copy of $P$ along the lower
boundary $Z\times\{0\}$ of each product $Z\times I$ in $U_k$.
The product together with its cap is just $P$ with an extra collar.
Recall that $V=\bigcup_{i\ge 1}U_i$, so $V(P)=\bigcup_{i\ge 1}U_i(P)$.
The pieces remain locally finite (\S\ref{subsec:attach}) since each cap
is attached to a single piece along a boundary component of $V$.

\begin{lemma}\label{lem:inject}
Each component of $r^{-1}(U_k(P))$ is a universal cover of $U_k(P)$.
For every component $Y_j$ of $Y$ the inclusion $Y_j\to W(P)$ induces
an injective homomorphism on fundamental groups.
\end{lemma}
\begin{proof}
At each step we attach a ball, a collared copy of $P$, or a product
$Y_j\times I$ along a $3$-ball. By van Kampen the new fundamental
group is a free product of the old group with that of the incoming
piece. In particular every inclusion of successive stages is injective
on fundamental groups.

Suppose a loop $\gamma$ in $U_k(P)$ admits a nullhomotopy
$F:D^2\to V(P)$. By local finiteness, the compact image of $F$ meets
only finitely many pieces. It therefore lies in $U_m(P)$ for some
$m\ge k$. Since $\pi_1U_k(P)\to\pi_1U_m(P)$ is injective, $\gamma$ is
already nullhomotopic in $U_k(P)$. Hence $\pi_1U_k(P)\to\pi_1V(P)$
is injective.

Let $C$ be a component of $r^{-1}(U_k(P))$ and let $\alpha$ be a loop
in $C$. Since $\wt W(P)$ is simply connected, $\alpha$ contracts in
$\wt W(P)$. Projecting this contraction by $r$ shows that $r\circ\alpha$
is nullhomotopic in $V(P)$ and hence, by the preceding paragraph, in
$U_k(P)$. By the covering homotopy property, a nullhomotopy of
$r\circ\alpha$ in $U_k(P)$ lifts to a nullhomotopy of $\alpha$ in $C$
\cite[\href{https://pi.math.cornell.edu/~hatcher/AT/ATch1.pdf\#page=40}{Proposition~1.30}]{Hat}.
It follows that $C$ is simply connected, so $r|_C$ is a universal covering.

For the second assertion take a lift of $Y_j$ in $V(P)$. It maps
homeomorphically onto $Y_j$ and is the lower boundary of a product
$Y_j\times I$. By the first two paragraphs, its inclusion induces an injective homomorphism to the fundamental
group of $V(P)$. Finally $s$ is a covering and hence injective on
fundamental groups.
\end{proof}

\subsection{Moving the attaching balls}\label{subsec:move}
There is a small difficulty with the description of $U_k$ as a
boundary connected sum. The attaching ball of $D_k$ can meet
several of the preceding manifolds. For example, it can cross the
$2$-sphere along which two parts of the upper boundary have been
joined. We move the attaching ball as in
\cite[\href{https://arxiv.org/pdf/2411.19400\#page=6}{Lemma~3.2}]{DHHRS}, keeping the lower
boundary fixed.

\begin{lemma}\label{lem:star}
For each $k$, the manifold $U_k$ is PL homeomorphic, relative to
a collar of its lower boundary, to a $4$-ball with finitely many products
$B_j\times I$ attached to it along pairwise disjoint $3$-balls in
its boundary. Each product is attached by just one ball in its upper
boundary. Consequently $U_k(P)$ has such a description with each
$Z\times I$ replaced by a collared copy of $P$.
\end{lemma}

\begin{proof}
We argue by induction, starting with the first $4$-ball. Suppose $f$ is the
homeomorphism for the preceding stage and $a:B^3\to \bd U_{k-1}$ parametrizes
the attaching ball of $D_k$. Its image lies in the connected upper boundary. In
the model for $U_{k-1}$ choose a small unused ball in the boundary of the
central $4$-ball, disjoint from all previous attaching balls.

By the PL disk theorem \cite[Theorem~3.34]{RS} there is an ambient isotopy of
the upper boundary carrying $fa(B^3)$ onto this unused ball. We prescribe the
image as a set, so that the possible reflection of a parametrization is
immaterial. This works also in a nonorientable boundary. Extend the isotopy over
a collar, keeping a neighborhood of the lower boundary fixed
\cite[Proposition~3.22(ii)]{RS}. Denote the final homeomorphism by $h$.

Attach $D_k$ in the model by $hfa$. The homeomorphism of the enlarged stage is
$hf$ on the old stage and the identity on $D_k$. They agree on the attaching
ball by the very choice of the gluing. There is no requirement that $h$ preserve
any of the old seams. If $D_k$ is a ball, absorb it into the central ball by
\cite[Corollary~3.16]{RS}. This proves the induction. Since the collar of the
lower boundary was fixed, we can attach the caps by the original maps.
\end{proof}

\begin{figure}[htb]
\centering
\begin{tikzpicture}[font=\small,
 ball/.style={draw=navy,fill=navy!5,circle,inner sep=2pt,minimum size=8mm},
 prod/.style={draw=sea,fill=sea!7,rounded corners=2pt,inner sep=4pt},
 blockcap/.style={draw=clay,fill=clay!7,rounded corners=2pt,inner sep=4pt},
 edge/.style={slate,thick}]
\node[ball] (d) at (0,0) {$B^4$};
\node[prod] (y) at (2.05,.76) {$Y_j\times I$};
\node[blockcap] (p) at (2.05,-.76) {$P$};
\draw[edge] (y)--(d)--(p);
\draw[-{Stealth[length=5pt]},navy] (3.5,0)--node[above,text=black]{lift}(4.9,0);
\node[prod] (a) at (7.26,0) {$\wt Y_j\times I$};
\foreach \z/\i in {1.09/1,0/2,-1.09/3}{
\node[ball] (b\i) at (9.67,\z) {$B^4$};
\node[blockcap] (c\i) at (11.25,\z) {$P$};
\draw[edge] (a)--(b\i)--(c\i);}
\draw[slate,dashed] (a)--(5.63,.87) (a)--(5.55,0) (a)--(5.63,-.87);
\end{tikzpicture}
\caption{One possible finite stage and a part of its universal cover.
Each edge stands for a common $3$-ball. A lifted product may meet
infinitely many balls. Each lifted cap meets only one.}
\label{fig:tree}
\end{figure}
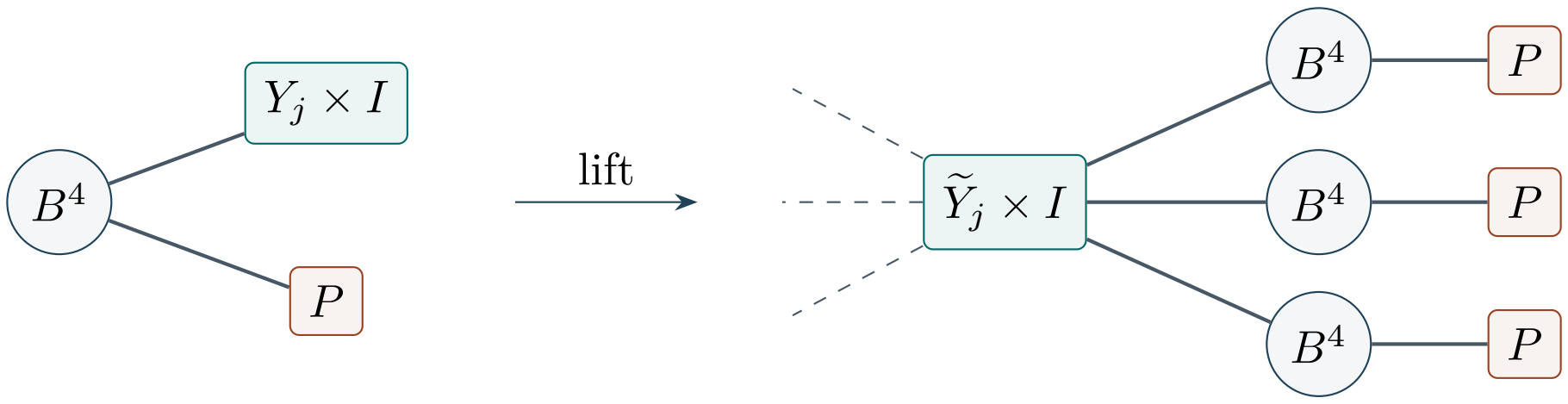

\subsection{A tree of manifolds}
We use the model of Lemma~\ref{lem:star} for one stage at a time,
lifted to its universal cover.
In the model of Lemma~\ref{lem:star} each piece injects on fundamental
groups. Its inverse image in the universal cover of the stage thus
consists of copies of its own universal cover. Suppressing the extra
collars, each piece upstairs is of one of the three forms
\begin{equation}\label{eq:pieces}
                       B^4,\qquad P,\qquad \wt Y_j\times I .
\end{equation}
In particular $P$ lifts intact since it is simply connected.

Make a graph with one vertex for each lifted piece and one edge
for each common $3$-ball. This graph is a \emph{tree}, i.e., it is connected
and has no circuits. Indeed, write the boundary sum $U_k(P)$
using joining handles $B^3\times I$. This produces a \emph{graph of spaces}
whose vertices correspond to the pieces and whose edges correspond
to the handles. Each handle joins two pieces along $B^3\times\{0\}$
and $B^3\times\{1\}$. Both attaching maps are injective on fundamental
groups since $B^3$ is simply connected. The graph of spaces therefore
lifts to a tree of spaces in the universal cover
\cite[\href{https://www.numdam.org/item/10.5802/afst.1744.pdf\#page=7}{\S2.2, Definition~2.7 and the paragraph following it}]{Kri}.

In the finite model all attaching balls are disjoint. Small evenly
covered charts upstairs meet at most two pieces, and at a common
ball the charts are obtained from the two sides of the gluing.
In particular the family of pieces is locally finite, even if some
vertices of the graph are incident to infinitely many edges.

It follows that any compact subset $K$ of $\Int\wt W(P)$ lies in the
interior of a finite tree of pieces~\eqref{eq:pieces}. Only the number of pieces is required to be finite. A product
piece may be noncompact. To see the assertion, enlarge $K$ to a compact
connected subset of the interior by taking finitely many closed
coordinate balls and paths joining them. Its image in $V(P)$ lies
in $\Int U_k(P)$ for some $k$. By Lemma~\ref{lem:inject} the enlarged
set lies in one lifted copy of the universal cover of the stage.
Take the pieces meeting a compact neighborhood of the set there
and join them by the finitely many paths in the tree that are needed.

\subsection{Embedding a finite tree}\label{subsec:ambient}
For every connected closed $3$-manifold $Y_j$ we have a PL embedding
of $\wt Y_j$ as an open subset of $S^3$. Indeed the deck group acts
properly discontinuously and cocompactly on $\wt Y_j$, so
\cite[\href{https://doi.org/10.4153/S0008414X24001081}{Theorem~1.1}]{GK} applies. The possibilities are $S^3$,
$\R^3$, $S^2\times\R$ and $S^3$ minus a tame Cantor set. Each is
homeomorphic to an open subset of $S^3$. For $S^2\times\R$ remove
two points from $S^3$. For the last case one may take the usual
Cantor set in an arc. The PL assertion follows from
\cite[Theorem~8.3A]{FQ}.

Put each product of the finite tree in a separate ball by means of
a boundary collar
\begin{equation}\label{eq:collar}
           \wt Y_j\times I\ \longrightarrow\ S^3\times I\
                \longrightarrow\ B^4,\qquad
           S^3\times\{1\}=\bd B^4 .
\end{equation}
In the model of Lemma~\ref{lem:star} each product $Y_j\times I$ is
attached along a single $3$-ball in its upper boundary. All lifts
of this ball lie in $\wt Y_j\times\{1\}$ and hence on the ambient
sphere $\bd B^4$.

\begin{proof}[Proof of Proposition~\ref{prop:main}]
Use the finite tree containing a neighborhood of $K$ and keep each
ball and each cap. Enlarge the product pieces to the ambient balls
in~\eqref{eq:collar}. Glue the resulting manifolds along the same
disks by the original PL maps. Removing a leaf at a time shows that
the result $A$ is a boundary connected sum of caps and balls. In this
argument a \emph{leaf} is a vertex joined to the rest of the tree
by one edge. Two balls joined along a boundary ball form a ball
\cite[Corollaries~3.15--3.16]{RS}.

Orient $\wt W(P)$ and equip each lifted cap with the induced
orientation. If $Y$ is orientable, orient $W(P)$ so that the inclusion of $P$
preserves orientation and use the orientation pulled back
from $W(P)$. In this case the cap
inclusions in the model of Lemma~\ref{lem:star} preserve the given
orientation since the collar of the lower boundary was fixed.
Orient each new
ambient ball so that its embedded product has the chosen orientation.
The gluings then produce the oriented boundary sum. By the PL disk theorem we can isotope the parametrized attaching
balls one at a time, keeping those already moved fixed, into standard boundary charts, respecting the gluing orientations.
Extending these isotopies over collars produces a PL homeomorphism from
$A$ to the underlying PL manifold of the smooth oriented boundary sum
\cite[Theorem~3.34 and Proposition~3.22(ii)]{RS}. On each piece this
homeomorphism is the identity outside the collar. Thus we can equip $A$ with
the usual smooth structure of the oriented boundary sum. In the
handle description this amounts to cutting each joining handle
$I\times B^3$ across $\{1/2\}\times B^3$.

The maps into the ambient pieces agree on the specified disks and
induce an injection of the finite tree into $A$. Indeed, every
identification in the target is along one of those disks, and their
preimages are exactly the original common disks. On the interior
this is an open PL embedding. For clarity, compose with the inclusion
of $A$ into its double, the union of two copies of $A$ along $\bd A$.
Invariance of domain shows that the image in the double is open. Since this
image lies on one side, it misses $\bd A$. We may now use
\eqref{eq:smooth} on the open neighborhood of $K$. The assertion
about fundamental groups is Lemma~\ref{lem:inject}.
\end{proof}

\hypersetup{linkcolor=navy,citecolor=sea,urlcolor=sea}
\section{Nonorientable boundary}\label{sec:non}

If $Y$ is nonorientable then every filling of $Y$ is nonorientable.
Its universal cover is orientable, but two copies of the same cap
upstairs can have opposite orientations. For example, the deck
transformation corresponding to an orientation reversing loop
interchanges the two orientations. We therefore use an argument
in which only one cap at a time needs a Stein structure.

\subsection{Classes coming from the boundary}
There is another difficulty. If we distinguish the caps by the
least genus of a surface representing any nonzero class, the
corresponding minimum in $\wt W$ may be attained in a product piece.
For example, for $Y_j=\mathbb{RP}^2\times S^1$ a lifted product is
$S^2\times\R\times I$. It contains the sphere
$S^2\times\{0\}\times\{1/2\}$. This sphere is essential in the
product whatever cap we use. It can be moved to the lower boundary
$S^2\times\R\times\{0\}$ of the product.

For any connected smooth $4$-manifold $W$ with boundary put
\begin{equation}\label{eq:quotient}
 Q(W)=H_2(\wt W)\big/
      \im\big(H_2(\bd\wt W)\longrightarrow H_2(\wt W)\big).
\end{equation}
We use ordinary singular homology, so each chain is a finite sum
of singular simplices. The boundary in~\eqref{eq:quotient} is the
inverse image of $\bd W$. In particular none of the hypersurfaces
along which we glued caps is part of this boundary.

Denote by $\nu(W)$ the least genus of a closed connected
oriented surface smoothly embedded in $\Int\wt W$ whose class is nonzero in $Q(W)$.
As before we assign the value $\infty$ to an empty minimum.
A diffeomorphism lifts to the universal covers and takes boundary to
boundary. Hence it preserves $\nu$.

\subsection{A family of caps with zero intersection form}
For a compact connected smooth $4$-manifold $A$ let $g(A)$ denote the
least genus of a closed connected oriented surface smoothly embedded in $\Int A$
representing a nonzero class in $H_2(A)$. Again we use $\infty$ if
there is no such surface.

\begin{lemma}\label{lem:zero}
For every positive integer $n$ there are compact simply connected
smooth $4$-manifolds $A_0,\ldots,A_n$, homeomorphic relative to their
common connected boundary $Z$, with the following properties.
\begin{enumerate}
\item Each $A_i$ embeds smoothly in $\Int B^4$.
\item The group $H_2(A_i)$ is infinite cyclic with zero intersection
form.
\item We have $g(A_0)=0$ and $g(A_i)=i+1$ for $1\leq i\leq n$.
In each case a generator realizes the minimum.
\end{enumerate}
\end{lemma}
\begin{proof}
Take $A_i=U(0)_i^{(n)}$ in \cite[\href{https://arxiv.org/pdf/1102.3049\#page=24}{\S9.1}]{AY}. Here
$U(0)_0^{(n)}=U(0)_{-1}^{(n)}$
\cite[\href{https://arxiv.org/pdf/1102.3049\#page=24}{\S9.1 and Figure~17}]{AY}; see also \cite[\href{https://arxiv.org/pdf/2501.18584\#page=13}{Theorem~3.7}]{Yas2}.
As in Lemma~\ref{lem:caps}, \cite[\href{https://arxiv.org/pdf/1102.3049\#page=18}{Theorem~5.16(1), (6)}]{AY} provides simple connectivity, the common connected boundary, the relative
homeomorphisms and the assertion about $H_2$ with its intersection form. By part~(5) each $A_i$
embeds in $U(0)=S^2\times B^2$, a tubular neighborhood of a round
$2$-sphere in $\Int B^4$. By part~(4) the zero section of $U(0)$
represents a generator in $A_0=U(0)_{-1}^{(n)}$. Thus $g(A_0)=0$.

Suppose $i>0$. We need a lower bound for the genus of every nonzero
multiple of a generator. For $m=0$ the parameters listed in
\cite[\href{https://arxiv.org/pdf/1102.3049\#page=24}{\S9.1}]{AY} are
$k=m_0=r_0=g_0=0$, $t_0=-1$ and $p_i=i+1$. By
\cite[\href{https://arxiv.org/pdf/1102.3049\#page=17}{Lemmas~5.13(1)(i) and~5.14}]{AY} a generator $v$
has a representative of genus $p_i=i+1$, and by the equality case
of Lemma~5.14 with $a_0=1$, $A_i$ admits a Stein
structure for which
\[
         \abs{\pair{c_1(A_i)}{v}}=2p_i-2=2i .
\]
For a representative $F$ of $av$, $a\ne 0$, the adjunction inequality implies $2g(F)-2\geq 2i\abs{a}$, since $av\cdot av=0$. This proves the
last assertion.
\end{proof}

\subsection{Keeping one cap}\label{subsec:projection}
Take $N$ of Lemma~\ref{lem:cover} for $B=Y\sqcup Z$ and form
$W(A)=N\cup_Z A$ as in \S\ref{sec:embed}. The next proposition
explains the reason for the ball embeddings in Lemma~\ref{lem:zero}.
The projection to a single summand is used in
\cite[\href{https://arxiv.org/pdf/2411.19400\#page=8}{proof of Theorem~4.1}]{DHHRS} and
\cite[\href{https://arxiv.org/pdf/2611.21967\#page=3}{proof of (3), p.~3}]{Bay}. Here we must also account for the lifted
boundary.

\begin{proposition}\label{prop:projection}
Suppose that the compact simply connected smooth cap $A$ has connected
boundary $Z$ and embeds smoothly in $\Int B^4$. For either
orientability of $Y$ we have
\[
                            \nu(W(A))=g(A).
\]
\end{proposition}

\begin{proof}
Write $W=W(A)$. First consider a nonzero class in $H_2(A)$
represented by a surface in $\Int A$. Lift that copy of the cap to $\wt W$. We claim that the lifted surface represents a nonzero class in
$Q(W)$.

To check the claim, project to the first cover $V(A)$. At each
finite stage we attach one manifold at a time along a $3$-ball. The Mayer--Vietoris sequence splits $H_2$ into a direct sum of the
second homology groups of the collared caps and the products
$Y_j\times I$. Each old summand is carried to itself in the next
stage. The same direct sum calculation therefore holds in $V(A)$.
Indeed, any cycle and any chain witnessing a relation between cycles
lie in some finite stage by compactness.

The image of the lifted surface in $V(A)$ has a nonzero coordinate
in one particular cap. Every class from $\bd V(A)$ has zero cap
coordinates, since each boundary component is the lower boundary
of a product $Y_j\times I$. Thus the projected class does not come from $\bd V(A)$.
It follows by naturality that the class upstairs does not come from
$\bd\wt W$. This proves $\nu(W)\leq g(A)$ when $g(A)$ is finite.

Conversely, let $F$ represent a nonzero class in $Q(W)$. Choose a
finite tree $E$ of the pieces~\eqref{eq:pieces} containing a
neighborhood of $F$, as in \S\ref{sec:embed}. Again by
Mayer--Vietoris,
\begin{equation}\label{eq:treeH}
       H_2(E)=\bigoplus_{\text{caps }C}H_2(C)
             \ \oplus\ \bigoplus_{\text{products }D} H_2(D).
\end{equation}
Each product retracts onto its lower boundary, which lies in
$\bd\wt W$ since Lemma~\ref{lem:star} fixes the lower boundary
of the finite stage. Thus if all cap coordinates of $[F]$ vanished in
\eqref{eq:treeH}, its image in $H_2(\wt W)$ would come from the
boundary. Choose one cap $C$ with a nonzero coordinate.

We will embed a neighborhood of $F$ in $C$ so that the class of
the resulting surface is still nonzero. Keep $C$ and put every
product into a ball as in~\eqref{eq:collar}. It remains to replace
the other caps by balls. Each of these caps is a leaf of the tree.
We have to place it in a ball so that its one attaching $3$-ball
lies on the boundary of the ambient ball.

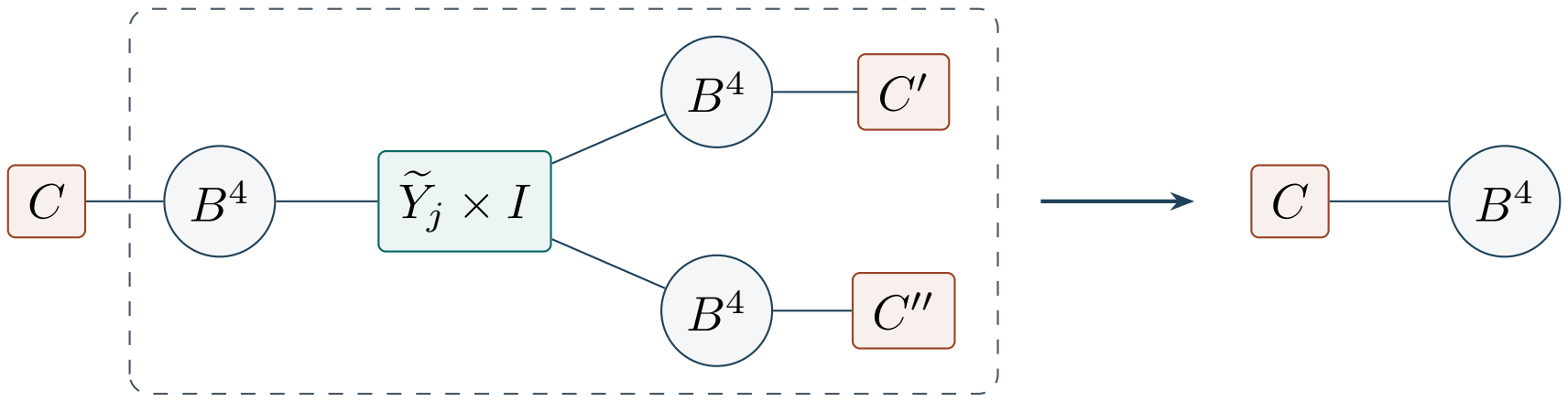
\begin{figure}[htb]
\centering
\begin{tikzpicture}[font=\small,
 ballnode/.style={draw=navy,fill=navy!5,circle,minimum size=8mm,inner sep=2pt},
 prodnode/.style={draw=sea,fill=sea!7,rounded corners=1.5pt,inner sep=4pt},
 capnode/.style={draw=clay,fill=clay!8,rounded corners=1.5pt,inner sep=4pt}]
\node[capnode] (c) at (0,0) {$C$};
\node[ballnode] (b) at (1.25,0) {$B^4$};
\node[prodnode] (p) at (3.02,0) {$\wt Y_j\times I$};
\node[ballnode] (d) at (4.84,.79) {$B^4$};
\node[ballnode] (e) at (4.84,-.79) {$B^4$};
\node[capnode] (f) at (6.19,.79) {$C'$};
\node[capnode] (g) at (6.19,-.79) {$C''$};
\draw[navy] (c)--(b)--(p)--(d)--(f) (p)--(e)--(g);
\draw[slate,dashed,rounded corners=4pt] (.60,-1.39) rectangle (6.87,1.39);
\draw[-{Stealth[length=5pt]},thick,navy] (7.18,0)--(8.29,0);
\node[capnode] (C) at (8.98,0) {$C$};
\node[ballnode] (D) at (10.53,0) {$B^4$};
\draw[navy] (C)--(D);
\end{tikzpicture}
\caption{Choose a cap $C$ on which $[F]$ has nonzero coordinate.
All pieces in the dashed rectangle embed together in a ball.
The resulting ambient manifold is $C\nat B^4$.}
\label{fig:projection}
\end{figure}

Here are the details of this last step. Regard a discarded cap as
smoothly embedded in $S^4$. Triangulate the cap smoothly and extend
the boundary triangulation over the closed exterior
\cite[\S20]{MS}. This determines the standard PL structure on the smooth
sphere, by the uniqueness part of the theorem of Whitehead. At an interior point of a boundary tetrahedron take a small
PL $4$-simplex on the exterior side meeting the cap in just one
$3$-face. Such a simplex can be chosen in a flat boundary chart.
The closure of the complement of this simplex in $S^4$ is a standard
PL $4$-ball by \cite[Corollary~3.13]{RS}. Move the attaching disk
of the cap onto the chosen face by a boundary isotopy extended over
a collar \cite[Theorem~3.34 and Proposition~3.22(ii)]{RS}. We have
removed a known simplex from the sphere. We need no information
about the topology of the exterior of the cap.

Glue all these ambient manifolds by the given identifications of
the attaching disks. The result is PL homeomorphic to $C$, since
all the other pieces are balls and the graph is a tree
(Figure~\ref{fig:projection}). Denote by $f$ the map of $E$ into
this manifold. The inclusion of $C$ induces an isomorphism on $H_2$
and all the other summands map through balls. Thus $f_*$ is projection
onto the chosen summand in~\eqref{eq:treeH}, followed by an
isomorphism. In particular $f_*[F]\ne 0$.

On the interior of $E$ the map is an open PL embedding by the
argument of Proposition~\ref{prop:main}. Compose it with a PL homeomorphism of the
ambient manifold onto $C$, a copy of $A$. Restrict it to an open
tubular neighborhood $O$ of $F$ and use the original smooth
structure of $A$ on the target. By~\eqref{eq:smooth} we get a
smooth embedded surface representing a nonzero class in $A$. One
can see directly why changing the smoothing causes no difficulty
here. The neighborhood $O$ retracts onto $F$, so $H_2(O)=\Z[F]$.
Even an arbitrary change of smoothing by a diffeomorphism between
the two structures on $O$ can only change this generator by a sign.
It follows that $g(F)\geq g(A)$. This also proves that if $g(A)$
is infinite, no such $F$ exists.
\end{proof}

\begin{proof}[Proof of Theorem~\ref{thm:non}]
Fix $n$ and let $Z$ and $A_0,\ldots,A_n$ be as in
Lemma~\ref{lem:zero}. Choose a smooth triangulation of $Z$ and extend it to a smooth
triangulation of each $A_i$ \cite[\S20, theorem of Whitehead]{MS}.
Glue each $A_i$ to the same $N$ using one fixed diffeomorphism
of $Z$ with the corresponding boundary component of $N$.
The homeomorphisms relative to $Z$ extend by the identity over $N$.
By Proposition~\ref{prop:projection} the resulting fillings $W_i$
satisfy
\[
              \nu(W_0)=0,\qquad \nu(W_i)=i+1
                              \quad(1\leq i\leq n).
\]
These values are all distinct. The assertion about fundamental groups
follows again from Lemma~\ref{lem:inject}.
\end{proof}

\begin{remark}\label{rem:limitation}
For a fixed auxiliary boundary $Z$, the genera $g(A)$ of the caps in Lemma~\ref{lem:zero} are bounded;
compare the discussion following \cite[\href{https://arxiv.org/pdf/2611.21967\#page=6}{Question~7}]{Bay}. Let $A$ be a simply connected
cap with $H_2(A)=\Z$ and zero intersection form. In the exact sequence
\[
      H_3(A,Z)\longrightarrow H_2(Z)\longrightarrow H_2(A)
                      \longrightarrow H_2(A,Z)
\]
the first group is $H^1(A)=0$ by Poincar\'e--Lefschetz duality.
By duality and the universal coefficient theorem, the last map is
the adjoint of the intersection form and hence is zero
\cite[Theorems~3.2 and~3.43]{Hat}. Consequently
$H_2(Z)\to H_2(A)$ is an isomorphism.

Represent a generator of $H_2(Z)$ by an embedded closed oriented
surface, as in Hatcher's \emph{Notes on Basic $3$-Manifold Topology},
\href{https://pi.math.cornell.edu/~hatcher/3M/3Mfds.pdf\#page=62}{Lemma~3.6, p.~61}. Choose a component
with nonzero class and push it into $\Int A$ along a collar. Its class
in $H_2(A)$ is nonzero, so its genus provides an upper bound for $g(A)$
depending only on $Z$. Thus for the caps of
Lemma~\ref{lem:zero} the auxiliary boundary has to vary if the genera
are to be unbounded. This leaves open the possibility of an infinite
family for a given nonorientable $Y$ by a different construction.
\end{remark}

\subsection*{Acknowledgements}
AI tools played a substantial role in developing the mathematical arguments and editing the manuscript. ChatGPT produced the initial draft. I then rewrote the manuscript with assistance from ChatGPT and Claude.

\end{document}